\documentclass[10pt]{article}
\usepackage{amsfonts}
\usepackage[leqno]{amsmath}
\usepackage{graphicx}
\usepackage{latexsym}
\usepackage{amsmath,amsfonts,amssymb,amsthm,mathrsfs,euscript,makeidx,color}
\usepackage{enumerate}
\allowdisplaybreaks[1]
\usepackage{multirow}

\def\sqr#1#2{{\vcenter{\vbox{\hrule height.#2pt
              \hbox{\vrule width.#2pt height#1pt \kern#1pt \vrule width.#2pt}
              \hrule height.#2pt}}}}
\def\5n{\negthinspace \negthinspace \negthinspace \negthinspace \negthinspace }
\def\4n{\negthinspace \negthinspace \negthinspace \negthinspace }
\def\3n{\negthinspace \negthinspace \negthinspace }
\def\2n{\negthinspace \negthinspace }
\def\1n{\negthinspace }

\def\ms{\medskip}

\newcommand{\R}{\mathbb{R}}
\newcommand{\C}{\mathbb{C}}
\newcommand{\Om}{\Omega}
\newcommand{\Gz}{{\Gamma_{0}}}
\newcommand{\Go}{{\Gamma_{1}}}
\newcommand{\eps}{\varepsilon}
\newcommand{\HD}{H^1_\Delta(\Omega)}
\newcommand{\norm}[1]{\left\lVert #1 \right\rVert}

\def\bde{\begin{definition}\label}
\def\ede{\end{definition}}
\def\be{\begin{equation}}
\def\bel{\begin{equation}\label}
\def\ee{\end{equation}}
\def\bt{\begin{theorem}\label}
\def\et{\end{theorem}}
\def\bc{\begin{corollary}\label}
\def\ec{\end{corollary}}
\def\bl{\begin{lemma}\label}
\def\el{\end{lemma}}
\def\bp{\begin{proposition}\label}
\def\ep{\end{proposition}}
\def\bas{\begin{assumption}\label}
\def\eas{\end{assumption}}
\def\br{\begin{remark}\label}
\def\er{\end{remark}}
\def\bex{\begin{example}\label}
\def\ex{\end{example}}
\def\ba{\begin{array}}
\def\ea{\end{array}}
\def\ben{\begin{enumerate}}
\def\een{\end{enumerate}}
\def\eps{\epsilon}
\def\square#1{\vbox{\hrule\hbox{\vrule height#1%
     \kern#1\vrule}\hrule}}
\def\rectangle#1#2{\vbox{\hrule\hbox{\vrule height#1%
     \kern#2\vrule}\hrule}}

\font\tenbb=msbm10 \font\sevenbb=msbm7 \font\fivebb=msbm5

\newfam\bbfam
\scriptscriptfont\bbfam=\fivebb \textfont\bbfam=\tenbb
\scriptfont\bbfam=\sevenbb

\newtheorem{theorem}{\indent Theorem}[section]
\newtheorem{definition}[theorem]{\indent Definition}
\newtheorem{proposition}[theorem]{\indent Proposition}
\newtheorem{corollary}[theorem]{\indent Corollary}
\newtheorem{lemma}[theorem]{\indent Lemma}
\newtheorem{remark}[theorem]{\indent Remark}
\newtheorem{example}[theorem]{\indent Example}

\newtheorem{assumption}[theorem]{\indent Assumption}

\makeatletter
   
   \@addtoreset{equation}{section}
\makeatother

\begin{document}
\title{\bf Robust error-feedback output regulation of a multi-dimensional wave equation
\footnote{This work is supported by the National Natural Science Foundation of China (no. 62173348, no. 12671543)
and Hunan Basic Science Research Center for Mathematical Analysis (2024JC2002)}}

\author{Jing Zhao
\footnote{HNP-LAMA, Central South University, Changsha, Hunan 410083, People's Republic of China
({zhaojing20040205@gmail.com}).},
~~~Hua-Cheng Zhou
\footnote{Corresponding author. HNP-LAMA, Central South University, Changsha, Hunan 410083, People's Republic of China (hczhou@amss.ac.cn).}
~~~Bao-Zhu Guo
\footnote{Academy of Mathematics and Systems Science, Academia Sinica, Beijing 100190, China
    ({bzguo@iss.ac.cn}).}
}

\maketitle

\begin{abstract}
We study robust output regulation of the displacement on the entire
controlled boundary of a multi-dimensional wave equation using only the
tracking error. The transfer map of an auxiliary boundary system is
compact on $L^2(\Gamma_1)$, whereas its realization from
$H^{-1/2}(\Gamma_1)$ to $H^{1/2}(\Gamma_1)$ is boundedly invertible at
Robin--Dirichlet nonresonant frequencies. This yields a necessary and
sufficient condition for solvability of the regulator equations for every
admissible channel quadruple. Under this nonresonance condition and the
Bardos--Lebeau--Rauch geometric control condition, we construct a low-gain
error-feedback controller with a first-order actuator filter and a
second-order sensor filter for prescribed finite-dimensional exosystems
with imaginary spectrum and possibly nontrivial Jordan blocks. The gains
use only nominal transfer function values at the target frequencies, and one
output-valued Jordan chain of maximal length per frequency suffices.
The homogeneous closed-loop semigroup is bounded and strongly stable,
with a quadratic resolvent bound and $\mathcal O(t^{-1/2})$ decay for
generator-domain initial states. The original tracking error converges
to zero in $H^{1/2}(\Gamma_1)$ for every finite-energy initial state.
For each sufficiently small fixed gain, the nominal controller achieves
regulation under arbitrary admissible channel changes and small spatial
Robin and real $L^\infty$ potential perturbations. The admissible
perturbation radius is common to all such gains.
\end{abstract}

\ms


\section{Introduction}
\label{sec:intro}

In this paper we study robust output regulation for a multi-dimensional wave equation
on a bounded domain $\Om\subset\R^n$, $n\ge2$, with $C^\infty$ boundary
split into two disjoint parts $\Gz$ and $\Go$. The control acts through
the Neumann boundary condition on $\Go$ and belongs to $H^{-1/2}(\Go)$,
while $\Gz$ carries a Robin condition with a positive coefficient. The
regulated output is the displacement on the whole of $\Go$, so the
tracking error is the boundary function
$e=\tau_1w-N_{\rm ref}p$, which takes values in $H^{1/2}(\Go)$ and is the
only signal available to the controller. The exogenous signal $p$ is
generated by a finite-dimensional exosystem whose spectrum is purely
imaginary and whose Jordan blocks may be nontrivial. Neither $p(0)$ nor
the channel coefficients that enter the plant are known.

Two features separate this problem from the regulation of a
finite-dimensional plant. The error is output valued in a Sobolev space
of fractional order while the control lives in its dual, so the plant is
a boundary control system with weak ports and the loop is not assembled
from bounded operators between the natural spaces. The robustness is
moreover required with respect to perturbations that move the domain of
the generator, namely a perturbation of the Robin coefficient on $\Gz$
and a real potential of either sign, and not merely with respect to
bounded perturbations of a fixed generator. A controller computed from a
nominal model has to remain admissible when the domain itself changes.

Robust regulation is well understood at the level of abstract linear
systems. The internal model principle for systems with unbounded control
and observation is established in \cite{PaunonenPohjolainen2014IMP}, and
the corresponding construction for stable well-posed systems is due to
\cite{RebarberWeiss2003}. Controller design and analysis 
 for regular linear systems
is developed in \cite{Paunonen2016}, with infinite-dimensional exosystems
in \cite{Paunonen2017}. For passive systems, stability and robust
regulation are treated in \cite{Paunonen2019}, and the combination of
passivity with strong stability in \cite{LiZhouWeiss2026auto}. The
CD-algebra approach of
\cite{HamalainenPohjolainen2000,HamalainenPohjolainen2010} and the
boundary control framework of \cite{HumalojaKurulaPaunonen2019} cover
further classes, and the state feedback regulator problem for regular
linear systems is solved in \cite{natarajan2014state}.

For partial differential equations the picture is more recent. Robust
regulation of the one-dimensional wave equation is obtained in
\cite{GuoMeng2021},  regulation of parabolic heat equation in \cite{Deutscher2015tac},
regulation of Schr\"{o}dinger equation in \cite{LiuJJGuoBZ2022tac},
and regulation of a stable/unstable wave equation with an unknown exosystem in \cite{LiZhouWeiss2025,ZhaoGuo2024}.
For the multi-dimensional heat equation, performance output
tracking with unmatched disturbances in \cite{ZhouGuoXiang2020tac}
and robust regulation on the same Sobolev boundary port used here is developed in \cite{ZhaoGuoPaunonen2025}.
These designs share the frequency-domain architecture of the present
paper, but the hyperbolic case responds differently. The heat semigroup
is analytic and its resolvent is bounded on the imaginary axis, whereas
the wave generator is not analytic. Under the geometric control condition
of \cite{BLR1992} the auxiliary damped wave system is exponentially
stable, yet the closed loop obtained by attaching an internal model to it
cannot inherit that stability. Its resolvent obeys
$\|R(i\beta)\|\le C(1+|\beta|^2)$ along the imaginary axis, and along that axis it grows
without bound for every admissible parameter
(Lemma~\ref{lem:noexp}). The decay rate is therefore read off from that
bound through \cite{BorichevTomilov2010}, and exponential stability is
lost.
Uniformity of such estimates under perturbation is the subject of
\cite{Paunonen2012}, and the operator-matrix setting in
\cite{Paunonen2014Matrices}.

None of the abstract results above decides the questions that the present
plant raises. They presuppose a well-posed plant whose generator is fixed,
and they do not select the Sobolev topology in which the regulator
equations are solvable for every admissible channel. They also leave open
solvability at the exogenous frequencies, where resonance with the
Dirichlet--Robin operator destroys uniqueness. Finally, they do not cover
perturbations that change the generator domain. The present paper
addresses these three points together.

The main contributions of this paper are as follows.

\begin{enumerate}
\item A sharp nonresonance criterion. For an arbitrary channel quadruple
in $L^2(\Om)\times H^{-1/2}(\Gz)\times H^{-1/2}(\Go)\times H^{1/2}(\Go)$,
the strong-trace boundary value problem \eqref{eq:universal_reg_strong}
has a unique solution $W\in\HD$ and determines a unique control profile in
$H^{-1/2}(\Go)$ if and only if $\omega^2\notin\sigma(A_{RD})$. Since
$A_{RD}\ge cI$, the condition is vacuous at $\omega=0$. It is necessary as
well as sufficient, so no weaker condition can replace it.

\item A boundary system with a graph-regular realization. The
auxiliary boundary system carries the weak Neumann input into the state space. Its
transfer map at a fixed frequency is compact on $L^2(\Go)$, and its
realization from $H^{-1/2}(\Go)$ to $H^{1/2}(\Go)$ is boundedly invertible
at the nonresonant frequencies. This inversion supplies the graph
regularity that the weak port requires, and it fixes the normalization of
the port once and for all.

\item A low-gain error feedback controller. The controller uses a
first-order actuator filter and a second-order sensor filter. Its gains
are computed from the nominal transfer function values at the exogenous
frequencies alone, without derivatives of the transfer function. One
output-valued Jordan chain of maximal length per frequency suffices, so
the internal model dimension is $\sum_{k}m_k$ and not
$\sum_{k}\sum_{\ell}m_{k,\ell}$. The realization is bounded, hence no
derivative of the tracking error is required.

\item Boundedness, a decay rate, and robustness. The homogeneous
closed-loop semigroup is bounded and strongly stable and satisfies a
quadratic resolvent bound, so it decays like $t^{-1/2}$ on the domain of
the generator by \cite{BorichevTomilov2010}. The tracking error converges
to zero in $H^{1/2}(\Go)$ for every finite-energy initial state. For each
sufficiently small fixed gain the nominal controller regulates the plant
under every admissible change of the channel quadruple and under small
real Robin and potential perturbations, and the admissible perturbation
radius is common to all such gains.
\end{enumerate}

The design is carried out in the frequency domain. At each exogenous
frequency the regulator equations are solved through the criterion of
Section~2, and the internal model is realized by a Jordan
chain attached to the boundary system. The gain is then taken small enough that
the closed loop is a bounded perturbation of a stable auxiliary system, and
the perturbation radius is chosen independently of that gain. The decay
rate is not chosen but forced, and two independent mechanisms produce it.
The exponent $2$ in the resolvent bound comes from the auxiliary boundary
system \eqref{eq:familytemplate}: the block $\eta$ is dissipative and of
relative degree one, so its dissipation rate $\operatorname{Re}P_2(i\beta)=
|P_2(i\beta)|^2\asymp c_2^2/\beta^2$ at high frequency, its inverse
contributes the factor $\beta^2$, and
\cite{BorichevTomilov2010} returns $t^{-1/2}$. The second-order sensor
filter acts elsewhere: it supplies two adjoint graph orders, makes the
effective perturbation a graph-order $(1,2)$ object, and renders the
Volterra kernel $\mathcal O(\eps(1+t)^{-3/2})$ integrable. With a first-order
sensor filter the same estimates give only $\mathcal O(\eps(1+t)^{-1})$, which is
not integrable (Remark~\ref{rem:twographs}). The two mechanisms are
independent, which is why both devices are needed.

The paper is organized as follows. Section~\ref{sec:model} introduces the
plant, the Sobolev boundary port, and proves the nonresonance criterion.
Section~\ref{sec:template} constructs the auxiliary boundary system and
computes its transfer at a fixed frequency. Section~\ref{sec:jordan_extension}
defines the exosystem and the perturbed plant, establishes the uniform
estimates, designs the controller, and proves boundedness, strong
stability, and convergence of the tracking error.
The uniform stability estimates are proved in Appendix~\ref{app:technical}.

\textbf{Notation:} Complex Hilbert-space inner products are linear in the first variable.
The set of all the bounded linear operators from $X$ to $Y$ is denoted by $\mathcal{L}(X,Y)$. If $Y=X$, then we write
$\mathcal{L}(X)$ instead of $\mathcal{L}(X,X)$. $A^*$ denotes the adjoint operator of $A$.
$\partial_t=\frac{\partial}{\partial t}$, $\partial_t^2=\frac{\partial^2}{\partial t^2}$,
$\Delta_x=\sum_{i=1}^n\frac{\partial^2}{\partial x_i^2}$, $\partial_\nu =\frac{\partial}{\partial \nu}$.
$\sigma(A)$, $\sigma_p(A)$ and $\rho(A)$ are, respectively, the spectrum, point spectrum and the resolvent sets of $A$.

\section{Problem Setting and Frequency-Domain Solvability}
\label{sec:model}

\subsection{Wave equation and common Sobolev boundary port}

Let $\Om\subset\R^n$ ($n\ge2$) be a bounded connected $C^\infty$ domain with \vspace{-1mm}
$$
\partial\Om=\Gz\,\cup\,\Go,
\quad
\Gz,\Go\ne\varnothing,
\quad
\operatorname{dist}(\Gz,\Go)>0,\vspace{-1mm}
$$
where $\Gz,\Go$ are unions of complete boundary components (no mixed-boundary junctions occur).
Throughout, $x\in\Omega$ denotes an interior point, $\zeta\in\partial\Om$ a boundary point, and $t\ge0$ time.
On the boundary, $w(\zeta,t)$ denotes the trace of $w(x,t)$.
With exterior normal $\nu$ and $p(t)\in\C^d$, we consider \vspace{-2mm}
\begin{equation}
\label{eq:plant}
\begin{cases}
\partial_t^2w(x,t)=\Delta_x w(x,t)+G(x)p(t),&x\in\Omega,\\
\partial_\nu w(\zeta,t)=-q\,w(\zeta,t)+M_1(\zeta)p(t),&\zeta\in\Gamma_0,\\
\partial_\nu w(\zeta,t)=u_s(\zeta,t)+M_2(\zeta)p(t),&\zeta\in\Gamma_1,
\end{cases}
\end{equation}
where $q>0$. $d$, the exosystem, and its channel columns are specified below. We assume \vspace{-2mm}
$$
G(\cdot)\in L^2(\Omega;\C^{1\times d}),\quad
M_1(\cdot)\in H^{-1/2}(\Gamma_0;\C^{1\times d}),\quad
M_2(\cdot)\in H^{-1/2}(\Gamma_1;\C^{1\times d}),
$$
and $N_{\rm ref}(\cdot)\in H^{1/2}(\Gamma_1;\C^{1\times d})$.
Write $\tau_k:H^1(\Omega)\to H^{1/2}(\Gamma_k)$ for the traces, $k=0,1$, and set \vspace{-1mm}
\begin{equation}
\label{eq:twoportspaces}
Y_0:=L^2(\Gamma_1),\quad
Y_+:=H^{1/2}(\Gamma_1),\quad
U_-:=H^{-1/2}(\Gamma_1),
\end{equation}
with continuous dense embeddings $Y_+\hookrightarrow{\,\iota_+\,}Y_0
\hookrightarrow{\,\jmath_0\,}U_-.$
The control input is $u_s(\cdot,t)\in H^{-1/2}(\Gamma_1)$, and its $L^2$ restriction
gives the compact-transfer benchmark, with the same zero-input generator. For PDE perturbations, fix \vspace{-1mm}
\begin{equation}
\label{eq:Qbdef}
n<p_b<\infty,
\qquad
\mathcal Q_b:=W^{1-1/p_b,p_b}(\Gamma_0;\R), \vspace{-1mm}
\end{equation}
so $\mathcal Q_b\hookrightarrow C(\Gamma_0)\hookrightarrow L^\infty(\Gamma_0)$.

The main goal of this paper is to design a controller that internally polynomially  strongly
stabilizes the system and makes the \textit{tracking error } \vspace{-1mm}
\begin{equation} \label{trac_er}
   e(\cdot,t) = y_o(\cdot,t)-y_r(\cdot,t) = \tau_1w(\cdot,t)-N_{\rm ref}(\cdot)p(t) \vspace{-1mm}
\end{equation}
converge to zero, while using only the tracking error as an input
signal available to the controller.

\subsection{The Robin--Dirichlet operator and frequency-domain solvability}

Set $V:=H^1(\Omega),\; H:=L^2(\Omega)$, $V_{RD}:=\{v(\cdot)\in H^1(\Omega):\tau_1v(\cdot)=0\}$.
For the rough Neumann data used below, introduce the maximal strong trace space \vspace{-1mm}
\begin{equation}
\label{eq:HDelta1}
H^1_{\Delta}(\Omega)
:=\{v(\cdot)\in H^1(\Omega):\Delta v(\cdot)\in L^2(\Omega)\},
\;
\|v(\cdot)\|_{H^1_{\Delta}}^2:=\|v(\cdot)\|_{H^1}^2+\|\Delta v(\cdot)\|_{L^2}^2. \vspace{-1mm}
\end{equation}
The continuous generalized normal trace $\partial_\nu:H^1_{\Delta}(\Omega)\to H^{-1/2}(\partial\Omega)$ is restricted
to each component without changing notation.
All operator domains below are specified by differential expressions and Sobolev trace conditions. Define the operator $A_{RD}$ as \vspace{-2mm}
$$
\begin{cases}
A_{RD}v(\cdot):=-\Delta v(\cdot),\\
D(A_{RD})
:=\{v(\cdot)\in H^1_{\Delta}(\Omega): 
\tau_1v(\cdot)=0 \text{ on }\Gamma_1, 
\partial_\nu v(\cdot)+q\tau_0v(\cdot)=0 \text{ on }\Gamma_0\}.
\end{cases}
$$
Green's identity shows that the operator $A_{RD}$ is associated with the symmetric coercive form
$$
a_{RD}(u,v)
=(\nabla u,\nabla v)_{L^2(\Omega)}
+q(\tau_0u,\tau_0v)_{L^2(\Gamma_0)},
\qquad u,v\in V_{RD}.
$$
It is seen that $A_{RD}$ is self-adjoint, and  the Poincar\'e inequality on $V_{RD}$ gives
$A_{RD}\ge cI$ for some $c>0$. Since $V_{RD}\hookrightarrow L^2(\Omega)$ is compact,
$A_{RD}$ has compact resolvent and thus $\sigma(A_{RD})=\sigma_p(A_{RD})=\{\lambda_1\leq\lambda_2\leq\ldots\}\subset [c,+\infty)$.
In particular, $0\in\rho(A_{RD})$.
We now state the exact strong-trace solvability criterion for the frequency-domain regulator equations.

\begin{theorem}\label{thm:NRiff}
Fix $\omega\in\R$. Given arbitrary \vspace{-1mm}
$$
G_\omega(\cdot)\in L^2(\Omega),\quad
M_{1,\omega}(\cdot)\in H^{-1/2}(\Gamma_0),\quad
M_{2,\omega}(\cdot)\in U_-,\quad
N_\omega(\cdot)\in Y_+,
$$
seek $W(x)\in H^1_{\Delta}(\Omega)$ and $U_\omega(\zeta)\in U_-$
satisfying the strong differential/trace boundary-value problem \vspace{-2mm}
\begin{equation}
\label{eq:universal_reg_strong}
\begin{cases}
(\Delta_x+\omega^2)W(x)=-G_\omega(x),&x\in\Omega,\\
\partial_\nu W(\zeta)+q\tau_0W(\zeta)=M_{1,\omega}(\zeta),&\zeta\in\Gamma_0,\\
\tau_1W(\zeta)=N_\omega(\zeta),&\zeta\in\Gamma_1, \vspace{-1mm}
\end{cases}
\end{equation}
and  \vspace{-1mm}
\begin{equation}
\label{eq:strongUdef}
U_\omega(\zeta):=\partial_\nu W(\zeta)-M_{2,\omega}(\zeta)\in U_-,\qquad \zeta\in\Gamma_1. \vspace{-1mm}
\end{equation}
The following are equivalent:
(a) for every quadruple above, \eqref{eq:universal_reg_strong} has a unique solution
$W(\cdot)\in H^1_{\Delta}(\Omega)$ and \eqref{eq:strongUdef} uniquely determines $U_\omega(\cdot)\in U_-$;
(b) $\omega^2\notin\sigma(A_{RD})$.
\end{theorem}
\begin{proof}
Put $V_D=\{\varphi\in H^1(\Omega):\tau_1\varphi=0\}$. For $N\in H^{1/2}(\Gamma_1)$,
by using trace lifting theorem \cite[Page 37, Theorem~1.5.1.2]{Grisvard1985},
we can take a function $R_N\in H^1(\Omega)$ such that $\tau_0R_N=0$ and $\tau_1R_N=N$.
Consider the form on $H^1(\Omega)\times H^1(\Omega)$, 
$a_1(v,\varphi)=(\nabla v,\nabla\varphi)+(v,\varphi)+q(\tau_0v,\tau_0\varphi).
$
Clearly, the form $a_1$ is continuous and coercive on $V_D$.
Moreover, since $M \in H^{-1/2}(\Gamma_0)$, $\tau_0 : H^1(\Omega) \to H^{1/2}(\Gamma_0)$ is
bounded, we have that $\varphi \mapsto \bigl\langle M, \tau_0 \varphi \bigr\rangle_{\Gamma_0}
- a_1(R_N, \varphi)$ is a bounded anti-linear functional on $V_D$, which, together with the {Lax--Milgram theorem},
gives a unique $v\in V_D$ satisfying $a_1(v,\varphi)=\langle M,\tau_0\varphi\rangle-a_1(R_N,\varphi)$
for every $\varphi\in V_D$ and $\norm{v}_{H^1(\Omega)} \le C_1( \norm{M}_{H^{-1/2}(\Gamma_0)} +
\norm{N}_{H^{1/2}(\Gamma_1)})$ for some $C_1>0$.
Set $L=R_N+v$. By using Green's identity, we have that 
$\Delta L=L\in L^2(\Omega)$, and
$(M,N)\mapsto L$ is bounded into $\HD$ and solves \vspace{-2mm}
\begin{equation}
\label{eq:L-equation}
\begin{cases}
(-\Delta_x+I)L(x)=0,&x\in\Omega,\\
\partial_\nu L(\zeta)+q\tau_0L(\zeta)=M(\zeta),&\zeta\in\Gamma_0,\\
\tau_1L(\zeta)=N(\zeta),&\zeta\in\Gamma_1. \vspace{-2mm}
\end{cases}
\end{equation}
Take $M(\cdot)=M_{1,\omega}(\cdot)$ and $N(\cdot)=N_\omega(\cdot)$,
and let $L$ be the solution of \eqref{eq:L-equation}. 
If $\omega^2\in\rho(A_{RD})$, then $(A_{RD}-\omega^2I)^{-1}$ exists and define
$W(\cdot):=L(\cdot)+(A_{RD}-\omega^2I)^{-1}[G_\omega(\cdot)+(1+\omega^2)L(\cdot)]$.
By $(A_{RD}-\omega^2I)^{-1}[G_\omega(\cdot)+(1+\omega^2)L(\cdot)]\in D(A_{RD})$ and \eqref{eq:L-equation},
we can see that $W(\cdot)$ solves \eqref{eq:universal_reg_strong}.
The uniqueness of the solution of \eqref{eq:universal_reg_strong}
follows from the fact that differences of two solutions belong to ${\rm Ker}(A_{RD}-\omega^2 I)=\{0\}$.
The normal-trace theorem then gives \eqref{eq:strongUdef}.

Conversely, assume that \eqref{eq:universal_reg_strong} is solvable with a unique $W(\cdot)$
for every quadruple and suppose that
$\omega^2 \in \sigma(A_{{RD}})$. Since $A_{\mathrm{RD}}$ is self-adjoint with real point spectrum,
we can choose  $0\ne\psi(\cdot)\in\ker(A_{RD}-\omega^2I)$ and quadruple $(\psi(\cdot),0,0,0)$.
Then \eqref{eq:universal_reg_strong} has a solution $W(\cdot)\in H^1_{\Delta}(\Omega)\cap D(A_{RD})$ satisfying
$A_{RD} W - \omega^2 W = - \Delta W - \omega^2 W= \psi\in {\rm Ran}(A_{RD} - \omega^2 I)$.
Note that for the self-adjoint operator $A_{RD}$,
${\rm Ran}(A_{\mathrm{RD}} - \omega^2 I) \subset {\rm Ker}(A_{\mathrm{RD}} - \omega^2 I)^{\perp}$.
This, jointly with $\psi \in {\rm Ker}(A_{\mathrm{RD}} - \omega^2 I)$, gives
$\psi \perp \psi$, hence $\psi = 0$, contradicting the choice of $\psi \neq 0$. Thus necessarily $\omega^2 \notin
\sigma(A_{RD})$.
\end{proof}

The channel class in Theorem~\ref{thm:NRiff} is maximal relative to the chosen
strong-trace realization: if $W\in H^1_\Delta(\Omega)$ and the control profile
is in $U_-$, then the interior equation forces $G_\omega\in L^2$, the Robin
trace forces $M_{1,\omega}\in H^{-1/2}(\Gamma_0)$, and the output trace forces
$N_\omega\in H^{1/2}(\Gamma_1)$. The identity defining $U_\omega$ then forces
$M_{2,\omega}\in H^{-1/2}(\Gamma_1)$.

\section{Auxiliary Boundary System}
\label{sec:template}

Fix $c_1,c_2>0$. Let $\eta(\zeta,t)\in Y_0$ be the {boundary state of this system} and
let $r(\zeta,t)\in Y_0$ be the auxiliary $L^2$ boundary input. Consider \vspace{-1mm}
\begin{equation}
\label{eq:template_forced}
\begin{cases}
\partial_t^2w(x,t)=\Delta_x w(x,t),&x\in\Omega,\\
\partial_\nu w(\zeta,t)=-q\,w(\zeta,t),&\zeta\in\Gamma_0,\\
\partial_\nu w(\zeta,t)=-c_1w(\zeta,t)+c_2\eta(\zeta,t)+r(\zeta,t),&\zeta\in\Gamma_1,\\
\partial_t\eta(\zeta,t)=-c_2\eta(\zeta,t)-\tau_1\partial_tw(\zeta,t),&\zeta\in\Gamma_1. \vspace{-1mm}
\end{cases}
\end{equation}
Write $v(x,t):=\partial_tw(x,t)$ and set
$
\mathcal H_T:=H^1(\Omega)\times L^2(\Omega)\times L^2(\Gamma_1),
$
with $X=(w(\cdot),v(\cdot),\eta(\cdot))$ and
$\widetilde X=(\widetilde w(\cdot),\widetilde v(\cdot),\widetilde\eta(\cdot))$, define \vspace{-1mm}
$$
\begin{aligned}
\langle X,\widetilde X\rangle_T
={}&(\nabla w(\cdot),\nabla\widetilde w(\cdot))_{L^2(\Omega)^n}
+q(\tau_0w(\cdot),\tau_0\widetilde w(\cdot))_{L^2(\Gamma_0)}\\
&+c_1(\tau_1w(\cdot),\tau_1\widetilde w(\cdot))_{L^2(\Gamma_1)}
+(v(\cdot),\widetilde v(\cdot))_{L^2(\Omega)}
+c_2(\eta(\cdot),\widetilde\eta(\cdot))_{L^2(\Gamma_1)}. \vspace{-1mm}
\end{aligned}
$$
The boundary Poincar\'e inequality makes this norm equivalent to the standard product energy norm.
We denote the induced norm by $\|X\|_T^2:=\langle X,X\rangle_T$.

Define the operator $\mathcal A_T$ as follows:
\begin{equation}\label{eq:ATstrongaction}
\begin{aligned}
\mathcal A_T(w,v,\eta)
=&(v,\Delta w,-c_2\eta-\tau_1v),\\
D(\mathcal A_T):=\{(w,v,\eta):\;&
w\in H^1_{\Delta}(\Omega),\ v\in H^1(\Omega),\ \eta\in Y_0,\\
&\partial_\nu w+q\tau_0w=0\ \text{on }\Gamma_0, \ 
\partial_\nu w+c_1\tau_1w=c_2\eta\ \text{on }\Gamma_1\},
\end{aligned}
\end{equation}

\begin{proposition}\label{prop:AT}
 $\mathcal A_T$ generates a contraction $C_0$-semigroup on $\mathcal H_T$. Moreover, $i\mathbb{R}\subset\rho(\mathcal A_T)$.
\end{proposition}

\begin{proof}
For any $X=(w,v,\eta)\in D(\mathcal A_T)$, by Green's identity, a direct calculation gives
$\operatorname{Re}\langle\mathcal A_TX,X\rangle_T
=-c_2^2\|\eta\|_{Y_0}^2$,
which shows that the operator $\mathcal A_T$ is dissipative.
Next, for $\lambda>0$, we
solve $(\lambda-\mathcal A_T)(w,v,\eta)=(f,g,h)$.
This equation can be rewritten equivalently as
$v=\lambda w-f$, $\eta=\frac{h+\tau_1f-\lambda\tau_1w}{\lambda+c_2},$
and \vspace{-2mm}
\begin{equation}
\label{eq:weak-equation}
\begin{cases}
(-\Delta+\lambda^2)w=g+\lambda f,&\Omega,\\
\partial_\nu w+q\tau_0w=0,&\Gamma_0,\\
\partial_\nu w+\Big(c_1+\dfrac{c_2\lambda}{\lambda+c_2}\Big)\tau_1w
=\dfrac{c_2}{\lambda+c_2}(h+\tau_1f),&\Gamma_1. \vspace{-1mm}
\end{cases}
\end{equation}
It is directly verified that the well-posedness of problem \eqref{eq:weak-equation}
in $H^1(\Omega)$ is equivalent to that of equation $a_\lambda(u, \varphi)=\ell(\varphi)$,
where $a_\lambda(u, \varphi):H^1(\Omega)\times H^1(\Omega)\to \mathbb{C}$ is defined by
$a_\lambda(u, \varphi)
= \bigl( \nabla u, \nabla \varphi)_{L^2(\Omega)}
  + \lambda^2 \bigl( u, \varphi)_{L^2(\Omega)}
  + q( \tau_0u, \tau_0 \varphi)_{L^2(\Gamma_0)}
  + ( c_1 + \frac{c_2 \lambda}{\lambda + c_2} )
    ( \tau_1 u, \tau_1 \varphi)_{L^2(\Gamma_1)}$
and $\ell(\varphi):H^1(\Omega)\to \mathbb{C}$ is defined by $\ell(\varphi)
= ( g + \lambda f, \varphi )_{L^2(\Omega)}
  + \frac{c_2}{\lambda + c_2}
    ( h + \tau_1f, \, \tau_1 \varphi)_{L^2(\Gamma_1)}$.
Clearly, ${\rm Re} a_\lambda$ is coercive. Moreover, $\ell$ is bounded
since $\varphi \mapsto \tau_1 \varphi : H^1(\Omega) \to H^{1/2}(\Gamma_1)$
and $h \in L^2(\Gamma_1)$, $\tau_1 f \in H^{1/2}(\Gamma_1)$.
By the Lax--Milgram theorem, there is a unique
$w\in H^1(\Omega)$ satisfying $a_\lambda(w,\varphi)=\ell(\varphi)$ for all $\varphi\in H^1(\Omega)$, with the estimate \vspace{-1mm}
$$
\|w\|_{H^{1}(\Omega)}\leq C_1(\|g+\lambda f\|_{L^{2}(\Omega)}
+\|h+\tau_1f\|_{H^{-1/2}(\Gamma_{1})})
$$
for some constant $C_1>0$.
Taking
$\varphi\in C_c^\infty(\Omega)$ in  $a_\lambda(w,\varphi)=\ell(\varphi)$ yields
$\Delta w=\lambda^2 w-g-\lambda f\in L^2(\Omega)$, and hence
$\|w\|_{H^1_\Delta(\Omega)}
\le C_2(\|f\|_{L^{2}(\Omega)}+\|g\|_{L^{2}(\Omega)}
+\|h+\tau_1f\|_{H^{-1/2}(\Gamma_{1})})$
for some $C_2>0$.
Green's identity shows that the two boundary conditions in
\eqref{eq:weak-equation} hold.
Hence, \eqref{eq:weak-equation} has a unique solution $w\in H^1_\Delta(\Omega)$.
This yields $v\in H^1(\Omega)$ and $\eta\in Y_0$. Hence $\lambda-\mathcal A_T$ is onto.
Since $D(\mathcal A_T)$ is dense in $\mathcal H_T$,
in view of the Lumer-Phillips theorem, $\mathcal A_T$ generates  a $C_0$-semigroup of contractions.

Next we show $i\mathbb{R}\subset\rho(\mathcal A_T)$.
For this purpose, we prove that (i) ${\rm Ker}(i\beta-\mathcal A_T)=\{0\}$ and
the claim (ii) Fredholm index of the operator $L_{\beta}$ is zero, where
$L_{\beta}: H^1_\Delta(\Omega)\to L^2(\Omega)\times H^{-1/2}(\Gamma_0)\times H^{-1/2}(\Gamma_1)$ is defined by $L_{\beta}w:=\bigl(-\Delta w-\beta^{2}w,\;\partial_{\nu}w+q\tau_{0}w,\;\partial_{\nu}w+(c_{1}+\alpha_{\beta})\tau_{1}w\bigr)$
with $\alpha_{\beta}:=\frac{c_{2}i\beta}{i\beta+c_{2}} (\alpha_{0}=0)$.

We first prove claim (i). If $\mathcal A_TX=i\beta X$, then the identities
$0=\operatorname{Re}\langle\mathcal A_TX,X\rangle_T=-c_2^2\|\eta\|_{Y_0}^2$ and
$- c_2 \eta - \tau_1v = \mathrm{i}\beta \eta$ give $\eta=0$ and $\tau_1v=0$.
Case 1: $\beta\ne0$, we have $v(\cdot)=i\beta w(\cdot)$ and $\Delta w+\beta^2 w = 0$ in $\Omega$.
The boundary condition gives $\tau_1w=\partial_\nu w=0$ on $\Gamma_1$.
Choose $\chi\in C^\infty(\overline{\Omega})$ with $\chi=1$ near $\Gamma_1$ and $\chi=0$ near $\Gamma_0$.
From $\tau_1w=0$ on $\Gamma_1$ and $-\Delta w=\beta^2w$ in $\Omega$,
it follows that $\chi w\in H_0^1(\Omega)$ and $(-\Delta+I)(\chi w)\in L^2(\Omega)$.
Hence \cite[Page 90, Theorem~2.2.2.3]{Grisvard1985} gives $w\in H^2$ in a neighborhood of $\Gamma_1$.
Since $(\Delta+\beta^2)w=0$ and $\tau_1w=\partial_\nu w=0$ on $\Gamma_1$, the
boundary unique continuation (Cauchy uniqueness) result of
\cite{SchmidtWeck1978} gives $w(\cdot)=0$ in $\Omega$.
Case 2: $\beta=0$, from $\mathcal A_TX = 0$, we get $v =0$, $\Delta w = 0$,
and $- c_2 \eta - \tau_1v = 0$, hence $\eta = 0$. The boundary conditions
reduce to $\partial_\nu w+q\tau_0w= 0$ on $\Gamma_0$ and $\partial_\nu w+c_1\tau_1w= 0$ on $\Gamma_1$.
Green's identity then gives
$0 =( \Delta w, w )_{L^2(\Omega)}= - \|{\nabla w}\|_{L^2(\Omega)}^2-q \|{\tau_0 w}\|_{L^2(\Gamma_0)}^2- c_1\|{\tau_1 w}\|_{L^2(\Gamma_1)}^2$,
so $\|{\nabla w}\|_{L^2(\Omega)} = 0$ and $\|{\tau_1w}\|_{L^2(\Gamma_1)} = 0$.
By the Poincar\'e inequality, we have $w = 0$ in $\Omega$. Hence $X = 0$.

It remains to prove claim (ii).
Note that the resolvent equation $(i\beta-A_{T})(w,v,\eta)=(f,g,h)$
is equivalent to $v=i\beta w-f$, $\eta=(h+\tau_{1}f-i\beta\tau_{1}w)/(i\beta+c_{2})$, and the
reduced Robin problem $L_{\beta}w=(g+i\beta f,\;0,\;\tfrac{c_{2}}{i\beta+c_{2}}(h+\tau_{1}f))$.
Analogously to the proof of the well-posedness for problem \eqref{eq:weak-equation}, one can show that for every
$(f,g_{0},g_{1})\in L^2(\Omega)\times H^{-1/2}(\Gamma_0)\times H^{-1/2}(\Gamma_1)$, the Robin problem \vspace{-2mm}
\begin{equation}
-\Delta w+w=f\ \text{ in }\Omega,\quad
\partial_{\nu}w+q\tau_{0}w=g_{0}\ \text{ on }\Gamma_{0},\quad
\partial_{\nu}w+c_{1}\tau_{1}w=g_{1}\ \text{ on }\Gamma_{1} \vspace{-1mm}
\end{equation}
admits a unique solution $w\in H^1_\Delta(\Omega)$, and the solution map
$S_1:L^2(\Omega)\times H^{-1/2}(\Gamma_0)\times H^{-1/2}(\Gamma_1)\to H^1_\Delta(\Omega)$ is bounded.
This implies that  $S_2:H^1_\Delta(\Omega)\to L^2(\Omega)\times H^{-1/2}(\Gamma_0)\times H^{-1/2}(\Gamma_1)$, $S_2w:=(-\Delta w+w,\;\partial_{\nu}w+q\tau_{0}w,\;\partial_{\nu}w+c_{1}\tau_{1}w)$
is bijective with bounded inverse $S_2^{-1}=S_1$.
Define $K_{\beta}w=((\beta^{2}+1)w,\;0,\;-\alpha_{\beta}\tau_{1}w)$. Then $L_{\beta}=S_2-K_{\beta}=S_2(I-S_2^{-1}K_{\beta})$.
Since $H^1_\Delta(\Omega)\hookrightarrow H^{1}(\Omega)\hookrightarrow\hookrightarrow L^{2}(\Omega)$ is compact and
$\tau_1:H^1_\Delta(\Omega)\hookrightarrow H^{1/2}(\Gamma_1)\hookrightarrow\hookrightarrow H^{-1/2}(\Gamma_1)$ is compact,
we know $K_{\beta}$ is compact from $H^1_\Delta(\Omega)$ to $L^2(\Omega)\times H^{-1/2}(\Gamma_0)\times H^{-1/2}(\Gamma_1)$,
which, jointly with the boundedness of $S_2^{-1}$ and Riesz-Schauder theory,
implies that $S_2^{-1}K_{\beta}$ is compact and thus $I-S_2^{-1}K_{\beta}$ is Fredholm with Fredholm index
$\operatorname{ind}(I-S_2^{-1}K_{\beta})=0$, and its range is closed.
Since $S_2$ is an isomorphism,
${\rm Ker}(L_{\beta})={\rm Ker}(I-S_2^{-1}K_{\beta}), {\rm Ran}(L_{\beta})=S_2({\rm Ran}(I-S_2^{-1}K_{\beta}))$,
so ${\rm Ran}(L_{\beta})$ is closed and $L_{\beta}$ is Fredholm. Moreover $S_2$ induces a Banach
space isomorphism $H^1_\Delta(\Omega)/{\rm Ran}(I-S_2^{-1}K_{\beta})\to L^2(\Omega)
\times H^{-1/2}(\Gamma_0)\times H^{-1/2}(\Gamma_1)/{\rm Ran}(L_{\beta})$.
Hence, Fredholm index $\operatorname{ind}L_{\beta}=\operatorname{ind}(I-S_2^{-1}K_{\beta})=0$.
Combining this with the trivial kernel ${\rm Ker}(i\beta-\mathcal A_T)=\{0\}$
established in claim (i), we obtain $i\R\subset\rho(\mathcal A_T)$.
\end{proof}

\section{Robust Error Feedback Control}
\label{sec:jordan_extension}

In this section, we design a controller using only the tracking error and without using its derivative.
The controller is calculated for the nominal plant and is kept fixed when
the disturbance coefficients, the Robin coefficient, and the potential
change. We treat the nominal and perturbed systems together. The nominal
system is obtained by taking the perturbations to be zero.

\subsection{Exosystem and plant perturbations}
\label{sec:exosystem}

Let $\omega_1,\ldots,\omega_N$ be distinct real numbers. For each $k$, let
$m_{k,\ell}\ge1$, $1\le\ell\le r_k$, be the lengths of the exosystem
Jordan blocks at $i\omega_k$, and put
$
m_k=\max_{1\le\ell\le r_k}m_{k,\ell},\
m=\sum_{k=1}^N m_k,\
d=\sum_{k=1}^N\sum_{\ell=1}^{r_k}m_{k,\ell}.
$
After a fixed change of coordinates, the exosystem can be rewritten as
\begin{equation}
\label{eq:exosystem}
\dot p(t)=Sp(t),\qquad
S=\operatorname{diag}_{k,\ell}J_{m_{k,\ell}}(i\omega_k),\qquad
p(0)=p_0\in\C^d,
\end{equation}
where $J_j(i\omega)=i\omega I+N_j$, $N_je_s=e_{s-1}$, and $e_0=0$.
The change of coordinates of exosystem only takes finite linear combinations of the
channel columns and therefore preserves their stated Sobolev spaces.
For the frequencies $\omega_k$, we make the following assumption:
\begin{assumption}
\label{ass:Frequencies-ass} For each $\omega_k$, $1\le k\le N$, it satisfies  $\omega_k^2\notin\sigma(A_{RD})$. 
\end{assumption}
By Theorem~\ref{thm:NRiff}, this assumption does not impose an additional condition when $\omega_k=0$.
The frequencies and maximum lengths $m_k$ are used in the controller design, while $p_0$ and the channel coefficients need not be known.

For the plant parameters, we write
\begin{equation}
\label{eq:parameter}
\mu=(q_1,h),\qquad \mu_0=(q,0),\qquad
\delta_\mu=\|q_1-q\|_{\mathcal Q_b}+\|h\|_{L^\infty(\Omega)},
\end{equation}
where $q_1-q\in\mathcal Q_b$ and $h\in L^\infty(\Omega;\R)$ are
real and independent of time. We consider
\begin{equation}
\label{eq:perturbedplant}
\begin{cases}
\partial_t^2w(x,t)=\Delta_xw(x,t)-h(x)w(x,t)+G(x)p(t),&x\in\Omega,\\
\partial_\nu w(\zeta,t)+q_1\tau_0w(\zeta,t)=M_1p(t),&\zeta\in\Gamma_0,\\
\partial_\nu w(\zeta,t)=u_s(\zeta,t)+M_2p(t),&\zeta\in\Gamma_1,\\
e(\zeta,t)=\tau_1w(\zeta,t)-N_{\rm ref}p(t),&\zeta\in\Gamma_1.
\end{cases}
\end{equation}
The nominal case is~\eqref{eq:plant}. The channel quadruple is arbitrary in
\begin{equation}
\label{eq:channelclass}
\begin{aligned}
\mathcal P={}&L^2(\Omega;\C^{1\times d})
\times H^{-1/2}(\Gamma_0;\C^{1\times d})
\times H^{-1/2}(\Gamma_1;\C^{1\times d})
\times H^{1/2}(\Gamma_1;\C^{1\times d}).
\end{aligned}
\end{equation}
Boundary equations with negative-order data are identities in
$H^{-1/2}(\Gamma_j)$. Multiplication of a channel by $p(t)$ is understood
columnwise. The real potential $h$ is not required to be nonnegative.

\begin{assumption}\label{ass:BLRGCC}
(Geometric control condition). In the  Bardos-Lebeau-Rauch sense of \cite{BLR1992}, there exists $T_{GCC}>0$
such that every maximally extended generalized bicharacteristic hits $\Gamma_1$
at a nondiffractive point within time $T_{GCC}$,
and none has infinite-order contact with the boundary.
The exclusion of infinite-order contact is the finite-contact framework of
\cite[Remark~1.9(1)]{LeRousseauLebeauTerpolilliTrelat2017}.
\end{assumption}

Throughout this section we impose Assumption \ref{ass:Frequencies-ass} and Assumption \ref{ass:BLRGCC}.
All neighborhoods below may be reduced finitely many times. Their radii
are chosen independently of the low-gain parameter $\eps$ and of the
channel quadruple. Constants may depend on the fixed geometry,
frequencies, maximal Jordan lengths, and design parameters.

\subsection{Uniform estimates for the boundary system}
\label{sec:templatefamily}

On the space $\mathcal H_T$ from Section~\ref{sec:template}, we define  \vspace{-1mm}
\begin{equation}
\label{eq:familytemplate}
\begin{aligned}
A_\mu(w,v,\eta)
={}&\bigl(v,\Delta w-h w,
-c_2\eta-\tau_1v\bigr),\\
D(A_\mu)=\{(w,v,\eta):\;&w\in H^1_\Delta(\Omega),\quad
v\in H^1(\Omega),\quad\eta\in L^2(\Gamma_1),\\
&\partial_\nu w+q_1\tau_0w=0\text{ on }\Gamma_0,\\
&\partial_\nu w+c_1\tau_1w=c_2\eta\text{ on }\Gamma_1\}. \vspace{-1mm}
\end{aligned}
\end{equation}
Comparing this with \eqref{eq:ATstrongaction}, it is seen that $A_{\mu_0}=\mathcal A_T$. In operator domains, each function denotes
its spatial profile, no pointwise interpretation of a negative-order trace is used. Utilizing the 
Poincar\'e inequality, one can choose $\kappa>0$ such that
\begin{equation}
\label{eq:coercivity}
\|\nabla\phi\|_{L^2}^2+\frac q2\|\tau_0\phi\|_{L^2(\Gamma_0)}^2
+c_1\|\tau_1\phi\|_{L^2(\Gamma_1)}^2
\ge\kappa\|\phi\|_{H^1(\Omega)}^2.
\end{equation}
For $\delta_\mu$
sufficiently small, $q_1\ge q/2$ and $\|h\|_\infty\le\kappa/2$.
The energy norm
\begin{equation}
\label{eq:templateenergy}
\begin{aligned}
\|(w,v,\eta)\|_\mu^2={}&\|v\|_{L^2(\Omega)}^2+\|\nabla w\|_{L^2}^2
+(q_1\tau_0w,\tau_0w)_{L^2(\Gamma_0)}\\
&+c_1\|\tau_1w\|_{L^2(\Gamma_1)}^2
+(hw,w)_{L^2(\Omega)}+c_2\|\eta\|_{L^2(\Gamma_1)}^2
\end{aligned}
\end{equation}
is then uniformly equivalent to the fixed norm on $\mathcal H_T$ with respect to $\mu$.
Indeed, the potential contributes at least
$-\|h\|_\infty\|w\|_{L^2(\Omega)}^2$, and~\eqref{eq:coercivity} applies.

We also use the auxiliary damped-wave operator on
$H^1(\Omega)\times L^2(\Omega)$, \vspace{-1mm}
\begin{equation}
\label{eq:dampedoperator}
\begin{aligned}
A_{D,\mu}(w,v)&=(v,\Delta w-hw),\\
D(A_{D,\mu})=\{(w,v)\in H^1_\Delta(\Omega)\times H^1(\Omega):\;&
\partial_\nu w+q_1\tau_0w=0\text{ on }\Gamma_0,\\
&\partial_\nu w+c_1\tau_1w+a_*\tau_1v=0\text{ on }\Gamma_1\}, \vspace{-1mm}
\end{aligned}
\end{equation}
where $a_*>0$ is a  fixed constant.
This auxiliary system is used for the stability analysis only, and its velocity trace is not measured by the controller.

\begin{lemma}
\label{lem:uniformtemplate}
Under Assumption~\ref{ass:BLRGCC}, there exist $\delta_0>0$, $M\ge1$,
$\gamma>0$, and $C>0$ such that, for $\delta_\mu<\delta_0$,
$A_{D,\mu}$ generates a semigroup satisfying
\begin{equation}
\label{eq:dampeddecay}
\|e^{tA_{D,\mu}}\|\le M e^{-\gamma t},\qquad t\ge0.
\end{equation}
Moreover, $A_\mu$ generates a contraction semigroup in
\eqref{eq:templateenergy}, and
\begin{equation}
\label{eq:templatebounds}
\sup_{\mu,t\ge0}\|e^{tA_\mu}\|<\infty,\qquad
i\R\subset\rho(A_\mu),\qquad
\|R(i\beta,A_\mu)\|\le C(1+|\beta|^2).
\end{equation}
The norms in these estimates are the fixed product norms, and the
constants are common to the stated parameter neighborhood.
\end{lemma}

The proof is given in Appendix~\ref{app:uniformtemplate}. It uses the
Robin change of variables on the full strong trace domains, followed by
the passive-coupling lifting estimate of
\cite[Proposition~2.6(c)]{NicaisePaunonenSeifert2025}
and a direct energy estimate for the coupled resolvent.
Both the domain calculation and the parameter-uniformity argument are
included there.
The power $2$ is not the object of an optimality claim.
It reflects the high-frequency roll-off of the first-order filter in
\eqref{eq:familytemplate}, whose real part equals $|P_2|^2$ on the
imaginary axis and therefore decays like $\beta^{-2}$. Only the linear
lower bound of Lemma~\ref{lem:noexp} is proved below, and no matching
exponent is claimed.

Since  $\rho(A_{\mu_0})$ is open and $0\in\rho(A_{\mu_0})$ by Proposition~\ref{prop:AT},
 we can fix $0<a<b<c_2/2$ sufficiently small so
that $-a,-b\in\rho(A_{\mu_0})$. The same Robin change of variables and
the resolvent identity show, after reducing $\delta_0$, that \vspace{-1mm}
\begin{equation}
\label{eq:filterpoles}
-a,-b\in\rho(A_\mu),\qquad
\sup_\mu\bigl(\|R(-a,A_\mu)\|+\|R(-b,A_\mu)\|\bigr)<\infty. \vspace{-1mm}
\end{equation}
Indeed, Appendix~\ref{app:uniformtemplate} gives the fixed-domain identity
\begin{equation}\label{eq:similaroperatorwithper}
\mathcal M_\mu^T A_\mu(\mathcal M_\mu^T)^{-1}
=A_{\mu_0}+\mathcal E_\mu^T,
\quad
\|\mathcal E_\mu^T\|_{\mathcal L(\mathcal H_T)}\le C\delta_\mu,
\end{equation}
where $\mathcal E_\mu^T(w,v,\eta)=(0,E_\mu w,0)$. 
By $\|\mathcal E_\mu^T\|_{\mathcal L(\mathcal H_T)}\le C\delta_\mu<C\delta_0$, reducing $\delta_0$ and using a
Neumann series, it is seen that $\bigl(I-\mathcal E_\mu^TR(\lambda,A_{\mu_0})\bigr)$ with $\lambda\in\{-a,-b\}$
is  uniformly invertible with respect to $\mu$.
Combining this with \eqref{eq:similaroperatorwithper} and the identity $\lambda I-A_{\mu_0}-\mathcal E_\mu^T
=\bigl(I-\mathcal E_\mu^TR(\lambda,A_{\mu_0})\bigr)
(\lambda I-A_{\mu_0})$ with $\lambda\in\{-a,-b\}$, we derive \eqref{eq:filterpoles}.
The numbers $a,b$ remain fixed throughout the design.

\subsection{Boundary input and frequency-domain equations}
\label{sec:frequencyproblems}

Let $A_{\mu,-1}$ be the extrapolation of $A_\mu$.
Let $\alpha(\lambda)=c_1+\dfrac{c_2\lambda}{c_2+\lambda}$. For $r\in H^{-1/2}(\Gamma_1)$, solve
\begin{equation}
\label{eq:inputlifting}
\begin{cases}
(1-\Delta+h)W_r(x)=0,&x\in\Omega,\\
\partial_\nu W_r(\zeta)+q_1\tau_0W_r(\zeta)=0,&\zeta\in\Gamma_0,\\
\partial_\nu W_r(\zeta)+\alpha(1)\tau_1W_r(\zeta)=r(\zeta),&\zeta\in\Gamma_1,
\end{cases}
\end{equation}
A simple calculation shows that \eqref{eq:inputlifting} is associated with $a_{\mu,1}(W_r,\varphi)
=\langle r,\tau_1\varphi\rangle$ for all $\varphi\in H^1(\Omega)$ where
$$
\begin{aligned}
a_{\mu,1}(u,\varphi)
:={}&(\nabla u,\nabla\varphi)_{L^2(\Omega)}
+((1+h)u,\varphi)_{L^2(\Omega)}\\
&+(q_1\tau_0u,\tau_0\varphi)_{L^2(\Gamma_0)}
+\alpha(1)(\tau_1u,\tau_1\varphi)_{L^2(\Gamma_1)},
\end{aligned}
$$
for $u,\varphi\in H^1(\Omega)$.
Since $\alpha(1)=c_1+\frac{c_2}{1+c_2}>0$, after reducing $\delta_0$ so that
$q_1\ge q/2$ and $\|h\|_{L^\infty(\Omega)}\le1/2$, we have
$$
\begin{aligned}
\operatorname{Re}a_{\mu,1}(\varphi,\varphi)
\geq{}&
\|\nabla\varphi\|_{L^2(\Omega)}^2
+\frac12\|\varphi\|_{L^2(\Omega)}^2\\
&+\frac q2\|\tau_0\varphi\|_{L^2(\Gamma_0)}^2
+\alpha(1)\|\tau_1\varphi\|_{L^2(\Gamma_1)}^2
\geq{}
\frac12\|\varphi\|_{H^1(\Omega)}^2.
\end{aligned}
$$
Thus $a_{\mu,1}$ is uniformly coercive. Moreover, by the trace theorem, we have
$|\langle r,\tau_1\varphi\rangle|
\le C\|r\|_{H^{-1/2}(\Gamma_1)}$ $
\|\varphi\|_{H^1(\Omega)}.
$
The Lax--Milgram theorem therefore gives a unique
$W_r\in H^1(\Omega)$ satisfying
$\|W_r\|_{H^1(\Omega)}
\le C\|r\|_{H^{-1/2}(\Gamma_1)},
$
with $C$ independent of $\mu$. Taking
$\varphi\in C_c^\infty(\Omega)$ in  $a_{\mu,1}(W_r,\varphi)
=\langle r,\tau_1\varphi\rangle$ 
gives
$\Delta W_r=(1+h)W_r\in L^2(\Omega)$,
and hence
$\|W_r\|_{H^1_\Delta(\Omega)}
\le C\|r\|_{H^{-1/2}(\Gamma_1)}$.
Green's identity recovers the two boundary conditions in
\eqref{eq:inputlifting} in
$H^{-1/2}(\Gamma_0)$ and $H^{-1/2}(\Gamma_1)$, respectively.
Hence, \eqref{eq:inputlifting} has a unique solution $W_r\in H^1_\Delta(\Omega)$.
Set \vspace{-1mm}
\begin{equation}
\label{eq:roughinput}
L_{\mu,*}r=\Big(W_r,W_r,-\frac{1}{1+c_2}\tau_1W_r\Big),
\quad B_\mu=(I-A_{\mu,-1})L_{\mu,*}. \vspace{-1mm}
\end{equation}
Thus $B_\mu$ maps $H^{-1/2}(\Gamma_1)$ boundedly into the extrapolation
space. For $\lambda\in\rho(A_\mu)$, by \eqref{eq:roughinput}
and the identity $I-A_{\mu,-1}=\lambda I-A_{\mu,-1}+(1-\lambda)I$, we obtain \vspace{-1mm}
\begin{equation}
\label{eq:inputresolvent}
R(\lambda,A_{\mu,-1})B_\mu
=L_{\mu,*}+(1-\lambda)R(\lambda,A_\mu)L_{\mu,*}. \vspace{-1mm}
\end{equation}
In particular its values belong to $\mathcal H_T$.
To identify the boundary input, let $A_{\mu,\max}$ have the same action
as $A_\mu$, with only the $\Gamma_0$ condition imposed (i.e., $D(A_{\mu,\max})=\{(w,v,\eta):\;w\in H^1_\Delta(\Omega),
v\in H^1(\Omega), \eta\in L^2(\Gamma_1), \partial_\nu w+q_1\tau_0w=0\text{ on }\Gamma_0\}$).
For $x=(w,v,\eta)\in D(A_{\mu,\max})$, put
$r=\partial_\nu w|_{\Gamma_1}+c_1\tau_1w-c_2\eta$.
Then a direct calculation shows $x-L_{\mu,*}r\in D(A_\mu)$ and
$A_{\mu,\max}L_{\mu,*}r=L_{\mu,*}r$. Hence \vspace{-1mm}
\begin{equation}
\label{eq:inputidentity}
A_{\mu,\max}x=A_{\mu,-1}x+B_\mu r.
\end{equation}
This proves that~\eqref{eq:roughinput} represents exactly the Neumann
boundary defect. It also shows that a different positive lifting
parameter gives the same input operator.

Define
$$
C(w,v,\eta)=\tau_1w,
\quad
P_\mu(\lambda)=C R(\lambda,A_{\mu,-1})B_\mu.
$$
Here $P_\mu(\lambda)$ maps $H^{-1/2}(\Gamma_1)$ to $H^{1/2}(\Gamma_1)$.
For $\lambda\in\rho(A_\mu)\setminus\{-c_2\}$, its value is the trace of the unique solution of \vspace{-2mm}
\begin{equation}\label{eq:transferproblem}
\begin{cases}
(\Delta-h-\lambda^2)W=0,&\Omega,\\
\partial_\nu W+q_1\tau_0W=0,&\Gamma_0,\\
\partial_\nu W+\alpha(\lambda)\tau_1W=r,&\Gamma_1. \vspace{-1mm}
\end{cases}
\end{equation}
The velocity and boundary-state components are
$\lambda W$ and $-\lambda\tau_1W/(\lambda+c_2)$, respectively.

\begin{lemma}
\label{lem:frequencyproblems}
Let Assumption \ref{ass:Frequencies-ass} hold.
After reducing $\delta_0$, for
every $k$ and every $\delta_\mu<\delta_0$, the problem \vspace{-2mm}
\begin{equation}
\label{eq:mixedproblem}
\begin{cases}
(\Delta-h+\omega_k^2)W=-F,&\Omega,\\
\partial_\nu W+q_1\tau_0W=g_0,&\Gamma_0,\\
\tau_1W=y_1,&\Gamma_1 \vspace{-1mm}
\end{cases}
\end{equation}
has a unique solution  $W$ in $H^1_\Delta(\Omega)$ and
\begin{equation}\label{eq:mixedestimate}
\|W\|_{H^1_\Delta}\le C_k\bigl(
\|F\|_{L^2(\Omega)}+\|g_0\|_{H^{-1/2}(\Gamma_0)}
+\|y_1\|_{H^{1/2}(\Gamma_1)}\bigr).
\end{equation}
Also $P_{\mu_0}(i\omega_k)$ is a bounded isomorphism from
$H^{-1/2}(\Gamma_1)$ onto $H^{1/2}(\Gamma_1)$, and
\begin{equation}
\label{eq:transfercontinuity}
\|P_\mu(i\omega_k)-P_{\mu_0}(i\omega_k)\|
\le C_k\delta_\mu.
\end{equation}
All constants are independent of $\mu$ in this neighborhood.
\end{lemma}

\begin{proof}
By Theorem~\ref{thm:NRiff} and its proof, \eqref{eq:mixedproblem} with  $\mu=\mu_0$
has a unique solution satisfying \eqref{eq:mixedestimate} at $\mu=\mu_0$.
We denote this solution by $R_k(F,g_0,y_1)$.
The constants below are numbered by their origin and are 
independent of $\mu$.
Define on $H^1_\Delta(\Omega)$ \vspace{-1mm}
$$
T_{\mu,k}W:=R_k\bigl(hW,(q_1-q)\tau_0W,0\bigr).
$$
Using the estimation \eqref{eq:mixedestimate} at $\mu=\mu_0$ with  data
$(hW,(q_1-q)\tau_0 W,0)$, we have $\|T_{\mu,k}W\|_{H^1_\Delta}\leq C_k^{(1)}(
\|hW\|_{L^2(\Omega)}+\|(q_1-q)\tau_0W\|_{H^{-1/2}(\Gamma_0)})$.
Since $\|hW\|_{L^2(\Omega)}\leq\|h\|_{L^\infty(\Omega)}$ $\|W\|_{L^2(\Omega)}
\leq\|h\|_{L^\infty(\Omega)}\|W\|_{H^1_\Delta}$ and
$\|(q_1-q)\tau_0W\|_{H^{-1/2}(\Gamma_0)}
\leq C_0\|q_1-q\|_{L^\infty(\Gamma_0)}\|W\|_{H^1(\Omega)},
$ for some $C_0>0$,
we have $\|T_{\mu,k}\|\le C_k^{(2)}\delta_\mu$.
It is easy to verify that the perturbed problem \eqref{eq:mixedproblem} is equivalent to
$$
(I+T_{\mu,k})W=R_k(F,g_0,y_1).
$$
The finite set of frequencies allows us to choose a common constant $C_*:=\max_{1\le k\le N}C_k^{(2)}$.
After reducing $\delta_0$ once, we may impose $C_*\delta_\mu\le \frac{1}{2}$ for all $\delta_\mu<\delta_0$.
Then $\|T_{\mu,k}\|\le1/2$, and thus $I+T_{\mu,k}$ is invertible with $\|(I+T_{\mu,k})^{-1}\|\leq2$, which gives
$W=(I+T_{\mu,k})^{-1}R_k(F,g_0,y_1)$.
This implies that \eqref{eq:mixedproblem} has a unique solution and that \eqref{eq:mixedestimate} holds with $C_k$ replaced by $2C_k^{(1)}$.

If $P_{\mu_0}(i\omega_k)r=0$, then it is seen that the corresponding solution $W\in D(A_{RD})$
and satisfies $(A_{RD}-\omega_k^2I)W=0$.
By Assumption \ref{ass:Frequencies-ass}, we have $W=0$ and therefore
$r=\partial_\nu W|_{\Gamma_1}=0$, which proves injectivity.
 For any $y\in H^{1/2}(\Gamma_1)$, Theorem~\ref{thm:NRiff} with $G_\omega=0, M_{1,\omega}=0, N_\omega=y$
gives a unique solution $W$ of \eqref{eq:universal_reg_strong} with $\tau_1W=y$. Taking
$r=\partial_\nu W|_{\Gamma_1}+\alpha(i\omega_k)y$, we have $y=P_{\mu_0}(i\omega_k)r$, which proves surjectivity.
The bounded inverse theorem proves the assertion about $P_{\mu_0}$.

Finally, let $W_\mu$ and $W_0$ solve~\eqref{eq:transferproblem} at
$\lambda=i\omega_k$ with the same $r$.
By \eqref{eq:inputresolvent},
$
R(i\omega_k,A_{\mu,-1})B_\mu r
=L_{\mu,*}r+(1-i\omega_k)R(i\omega_k,A_\mu)L_{\mu,*}r.
$
Its first component is $W_\mu$, and the product norm on $\mathcal H_T$ dominates
$\|\cdot\|_{H^1(\Omega)}$ on that component. Since
$\|L_{\mu,*}r\|_{\mathcal H_T}\leq C\|W_r\|_{H^1_\Delta(\Omega)}
\le C_0'\|r\|_{H^{-1/2}(\Gamma_1)}$, \eqref{eq:templatebounds} gives
$$
\|W_\mu\|_{H^1(\Omega)}
\leq(1+{(1+\omega_k^2)^{1/2}}\,C(1+\omega_k^2))C_0'\|r\|_{H^{-1/2}(\Gamma_1)}
=:C_k^{(3)}\|r\|_{H^{-1/2}(\Gamma_1)}.
$$
Since the interior equation at $\lambda=i\omega_k$ is
$\Delta W_\mu=(h-\omega_k^2)W_\mu$, the common bound on
$\|h\|_\infty\le\kappa/2$ (after reducing $\delta_0$) yields
$$
\|\Delta W_\mu\|_{L^2(\Omega)}
\le (\|h\|_\infty+\omega_k^2)\|W_\mu\|_{L^2(\Omega)}
\le C_k^{(3)}\|r\|_{H^{-1/2}(\Gamma_1)}.
$$
Consequently, enlarging $C_k^{(3)}$ if necessary,
$\|W_\mu\|_{H^1_\Delta}\le C_k^{(3)}\|r\|_{H^{-1/2}(\Gamma_1)}$.
Subtract the equations for $W_0$ ($\mu_0=(q,0)$) from those for $W_\mu$ to give
$$
\begin{cases}
(\Delta+\omega_k^2)(W_\mu-W_0)=hW_\mu,&\Omega,\\
\partial_\nu(W_\mu-W_0)+q\tau_0(W_\mu-W_0)
=-(q_1-q)\tau_0W_\mu,&\Gamma_0,\\
\partial_\nu(W_\mu-W_0)+\alpha(i\omega_k)\tau_1(W_\mu-W_0)=0,&\Gamma_1.
\end{cases}
$$
By Proposition \ref{prop:AT} and its proof, 
for the nominal parameters, the solution map
\begin{equation}
S_0:\ (F,g_0,g_1)\longmapsto V,
\qquad
\begin{cases}
(\Delta+\omega_k^2)V=-F, & \Om,\\
\partial_\nu V+q\tau_0 V=g_0, & \Gz,\\
\partial_\nu V+\alpha(i\omega_k)\tau_1 V=g_1, & \Go,
\end{cases}
\end{equation}
from $L^2(\Omega)\times H^{-1/2}(\Gamma_0)\times H^{-1/2}(\Gamma_1)$ to $H^1_{\Delta}(\Omega)$ is bounded.
Moreover, by the Fredholm index argument in Proposition~\ref{prop:AT}, we have $S_0^{-1}$ exists and bounded.
Applying $S_0$ to $(-hW_\mu,\ (q-q_1)\tau_0 W_\mu,\ 0)$, we obtain
$$
\begin{aligned}
\|W_\mu-W_0\|_{H^1_{\Delta}(\Omega)}
&\le C_k^{(4)}(\|hW_\mu\|_{L^2(\Omega)}+\|(q-q_1)\tau_0 W_\mu\|_{H^{-1/2}(\Gamma_0)})\\
&\le C_k^{(4)}(\|h\|_{L^\infty(\Omega)}\|W_\mu\|_{H^1_{\Delta}(\Omega)}
+C\|q_1-q\|_{L^\infty(\Gamma_0)}\|W_\mu\|_{H^1(\Omega)})\\
&\le C_k^{(4)}\delta_\mu\|r\|_{H^{-1/2}(\Gamma_1)}.
\end{aligned}
$$
Taking the trace $\tau:H^1_{\Delta}(\Omega)\to H^{1/2}(\Gamma_1)$ (continuous) and using
$P_\mu(i\omega_k)r=\tau_1 W_\mu$, $P_{\mu_0}(i\omega_k)r=\tau_1 W_0$, we obtain
$\|(P_\mu(i\omega_k)-P_{\mu_0}(i\omega_k))r\|_{H^{1/2}(\Gamma_1)}
=\|\tau_1W_\mu-\tau_1W_0\|_{H^{1/2}(\Gamma_1)}$ $\leq C_k^{(5)}\delta_\mu\|r\|_{H^{-1/2}(\Gamma_1)},
$
which gives \eqref{eq:transfercontinuity} with $C_k$ replaced by $C_k^{(5)}$. Since all the constants may be enlarged, \eqref{eq:mixedestimate} and \eqref{eq:transfercontinuity} hold with $C_k:=\max\{2C_k^{(1)},C_k^{(5)}\}$.
\end{proof}

For comparison, the $L^2(\Gamma_1)$ transfer is
$\iota_+P_{\mu_0}(i\omega_k)\jmath_0$. It is compact because
$\iota_+$ is compact, and therefore cannot be onto the infinite-dimensional
space $L^2(\Gamma_1)$. The bounded inverse used below is on the stated
Sobolev port, not on an $L^2$ port.

\begin{remark}
\label{rem:transmissionzeros}
We relate Assumption~\ref{ass:Frequencies-ass} to the transmission zeros of the {boundary system}.
By Proposition~\ref{prop:AT}, $i\R\subset\rho(A_{\mu_0})$, so
$P_{\mu_0}(i\beta)$ is defined for every $\beta\in\R$. We call
$i\beta$ a transmission zero if $P_{\mu_0}(i\beta)r(\cdot)=0$ for some
nonzero $r(\cdot)\in H^{-1/2}(\Gamma_1)$. For the present realization,
\begin{equation}
\label{eq:transferzerokernel}
{\rm Ker} P_{\mu_0}(i\beta)
=\{\partial_\nu\psi|_{\Gamma_1}:\psi(\cdot)\in{\rm Ker}(A_{RD}-\beta^2I)\}.
\end{equation}
Indeed, zero output in~\eqref{eq:transferproblem}, with $\mu=\mu_0$ and
$\lambda=i\beta$, imposes $\tau_1W(\cdot)=0$. Hence
$W(\cdot)\in\ker(A_{RD}-\beta^2I)$ and
$r(\cdot)=\partial_\nu W|_{\Gamma_1}$. Conversely, each such eigenfunction
solves that boundary problem with this input and zero output. Its normal
trace vanishes only when the eigenfunction is zero, by uniqueness in
Proposition~\ref{prop:AT}. Since $A_{RD}$ has compact resolvent,
Theorem~\ref{thm:NRiff}, with the input choice
$r=\partial_\nu W|_{\Gamma_1}+\alpha(i\beta)\tau_1W$, gives
\begin{equation}
\label{eq:NRtransferzeros}
\begin{aligned}
\beta^2\notin\sigma(A_{RD})
&\quad\Longleftrightarrow\quad
P_{\mu_0}(i\beta)\text{ is a bounded isomorphism}\\
&\quad\Longleftrightarrow\quad
 i\beta\text{ is not a transmission zero of }P_{\mu_0}.
\end{aligned}
\end{equation}
Thus Assumption \ref{ass:Frequencies-ass} excludes transmission zeros, not poles of the
stabilized boundary system, and zero frequency is automatically allowed. The
isomorphism in~\eqref{eq:NRtransferzeros} is from
$H^{-1/2}(\Gamma_1)$ onto $H^{1/2}(\Gamma_1)$. This equivalence uses the
elliptic boundary problem and does not assert that injectivity implies
surjectivity for a general infinite-dimensional transfer operator.
\end{remark}

\subsection{Design of the error feedback controller}
\label{sec:controllerdesign}

The actuator and sensor transfer functions are
$$
h_a(\lambda)=\frac{a}{\lambda+a},\quad
h_s(\lambda)=\frac{b^2}{(\lambda+b)^2}.
$$
For the cascade define
\begin{equation}
\label{eq:filteredtransfer}
P_f^\mu(\lambda)=h_s(\lambda)P_\mu(\lambda)h_a(\lambda),\quad
P_k=P_f^{\mu_0}(i\omega_k),\quad P_k^\mu=P_f^\mu(i\omega_k).
\end{equation}
A bounded state-space realization will be given below. Since the scalar
factors are nonzero on the imaginary axis, Lemma~\ref{lem:frequencyproblems}
gives
\begin{equation}
\label{eq:targettransfers}
\begin{aligned}
&P_k:H^{-1/2}(\Gamma_1)\longrightarrow H^{1/2}(\Gamma_1)
\quad\hbox{is a bounded isomorphism},\\
&\|P_k^\mu-P_k\|\le C\delta_\mu,\qquad 1\le k\le N.
\end{aligned}
\end{equation}
At a zero target frequency the scalar factors both equal one.
The nonzero scalar factors also leave the imaginary-axis transmission
zeros unchanged, see Remark~\ref{rem:transmissionzeros}.
All inverses used in the controller are nominal inverses $P_k^{-1}$.

Write $z=(z_{k,j})_{1\le k\le N,\,1\le j\le m_k}$ and define the bounded
internal-model operators on $H^{1/2}(\Gamma_1;\C^m)=[H^{1/2}(\Gamma_1)]^m$ by
\begin{equation}
\label{eq:internalmodel}
G_1=\operatorname{diag}_{k=1}^N J_{m_k}(i\omega_k),\qquad
G_2y=\operatorname{col}_{k=1}^N(0,\ldots,0,y).
\end{equation}
For each $k$, the $k$-th chain $z_k=(z_{k,1},\dots,z_{k,m_k})$ takes values in $[H^{1/2}(\Gamma_1)]^{m_k}$.
The block $J_{m_k}(i\omega_k)$ acts on $[H^{1/2}(\Gamma_1)]^{m_k}$, and its scalar
entries multiply the individual components $z_{k,j}\in H^{1/2}(\Gamma_1)$.
The operator $G_1$ acts on $z=(z_{k,j})\in [H^{1/2}(\Gamma_1)]^m$.
Thus one $H^{1/2}(\Gamma_1)$-valued chain is used at each frequency, which makes
the internal model infinite-dimensional. The integer $m_k$ counts
the components of the chain at frequency $i\omega_k$.
Now, for each $k$, choose a real monic Hurwitz polynomial
\begin{equation}
\label{eq:hurwitz}
p_k(\lambda)=\lambda^{m_k}+a_{m_k-1,k}\lambda^{m_k-1}
+\cdots+a_{1,k}\lambda+a_{0,k}.
\end{equation}
For example, $p_k(\lambda)=(\lambda+\rho_k)^{m_k}$, $\rho_k>0$, is
admissible. For $0<\eps\le1$ set
\begin{equation}
\label{eq:simplegains}
\begin{aligned}
K_{k,j}^{\eps}&=-\eps^{m_k-j+1}a_{j-1,k}P_k^{-1},
\quad 1\le j\le m_k,\\
K^{\eps}z&=\sum_{k=1}^N\sum_{j=1}^{m_k}K_{k,j}^{\eps}z_{k,j}.
\end{aligned}
\end{equation}
In the design of $K^\eps$, only the transfer function values $P_k$ are needed while the transfer function derivatives do not enter
the design. The gain $K^{\varepsilon}_{k,1}$
is an isomorphism because $a_{0,k}\ne0$. The different powers of $\eps$ give the estimates needed for the Jordan blocks.

We propose the error feedback controller \vspace{-1mm}
\begin{equation}
\label{eq:Jphysicalcontroller}
\begin{cases}
\partial_t\theta(\cdot,t)&=-c_2\theta(\cdot,t)+c_2e(\cdot,t),\\
\partial_ts_1(\cdot,t)&=-bs_1(\cdot,t)+be(\cdot,t),\\
\partial_ts_2(\cdot,t)&=-bs_2(\cdot,t)+bs_1(\cdot,t),\\
\partial_tz(\cdot,t)&=G_1z(\cdot,t)+G_2s_2(\cdot,t),\\
\frac{d}{dt}\chi(\cdot,t)&=-a\chi(\cdot,t)+aK^{\eps}z(\cdot,t),\\
u_s(\cdot,t)&=-(c_1+c_2)e(\cdot,t)+c_2\theta(\cdot,t)+\chi(\cdot,t). \vspace{-1mm}
\end{cases}
\end{equation}
Here $\theta(\cdot,t)\in L^2(\Gamma_1)$,
$s_1(\cdot,t),s_2(\cdot,t)\in H^{1/2}(\Gamma_1)$,
$z(\cdot,t)\in [H^{1/2}(\Gamma_1)]^m$, and
$\chi(\cdot,t)\in H^{-1/2}(\Gamma_1)$.
The last two equations hold in $H^{-1/2}(\Gamma_1)$ and canonical embeddings
are understood in the sums. It is seen from \eqref{eq:Jphysicalcontroller} that the only measured signal is the regulation error $e(\cdot,t)$.
Neither the exosystem state, nor the reference, nor the plant velocity is measured separately.
In particular, all the operators implemented in the controller \eqref{eq:Jphysicalcontroller} are independent of $q_1,h,G,M_1,M_2,N_{\rm ref}$.

\begin{figure}[!ht]
\centering
\includegraphics[width=0.6\linewidth]{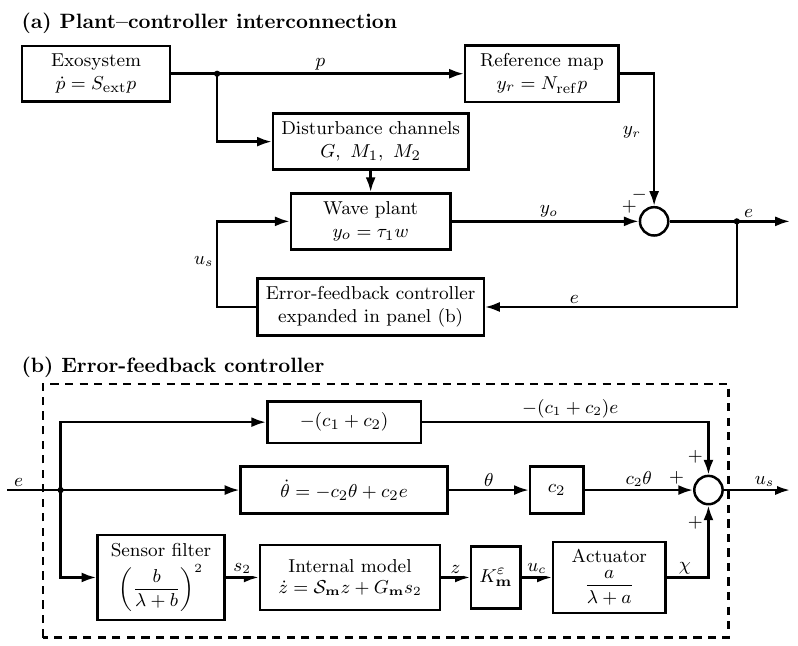}
\caption{\noindent Error-feedback regulation architecture.
(a) Plant--controller interconnection, where only the regulation error
$e=y_o-y_r$ is measured.
(b) Controller realization consisting of the dynamic boundary compensator,
the second-order sensor filter, the internal model, and the first-order
actuator filter.}
\label{fig:error-feedback-architecture}
\end{figure}

Figure~\ref{fig:error-feedback-architecture} shows this interconnection.
The actuator output $\chi$ is only one of the three terms in $u_s$.

For the combined plant and controller state use the space
$$
\begin{aligned}
\mathcal H_e={}&H^1(\Omega)\times L^2(\Omega)\times L^2(\Gamma_1)
\times [H^{1/2}(\Gamma_1)]^2
\times [H^{1/2}(\Gamma_1)]^m\times H^{-1/2}(\Gamma_1),
\end{aligned}
$$ 
with its fixed product norm. For an ordered spatial profile
$X=(w,v,\theta,s_1,s_2,z,\chi)$, the homogeneous operator is
\begin{equation}
\label{eq:physicaloperator}
\begin{aligned}
A_e^{\mu,\eps}X=\bigl(&v,\Delta w-hw,-c_2\theta+c_2\tau_1w,\\
&-bs_1+b\tau_1w,-bs_2+bs_1,G_1z+G_2s_2,-a\chi+aK^\eps z\bigr),\\
D(A_e^{\mu,\eps})=\{X\in\mathcal H_e:\;&w\in H^1_\Delta(\Omega),\quad
v\in H^1(\Omega),\\
&\partial_\nu w+q_1\tau_0w=0\text{ on }\Gamma_0,\\
&\partial_\nu w=-(c_1+c_2)\tau_1w+c_2\theta+\chi
\text{ on }\Gamma_1\}.
\end{aligned}
\end{equation}

We state the main robust regulation results as follows:

\begin{theorem}\label{thm:robustregulation}
Let Assumption \ref{ass:Frequencies-ass} and Assumption \ref{ass:BLRGCC} hold.
Fix the nominal plant, the frequencies, maximal Jordan lengths, filter poles, and polynomials~\eqref{eq:hurwitz}.
For the closed-loop system consisting of the perturbed plant \eqref{eq:perturbedplant} and the controller \eqref{eq:Jphysicalcontroller}, there exist
$\delta_*>0$ and $\eps_*>0$ such that the same $\delta_*$ works for
all $0<\eps<\eps_*$. For each such $\eps$, keep the controller
\eqref{eq:Jphysicalcontroller}--\eqref{eq:simplegains} fixed. Then the
following assertions hold whenever $\delta_\mu<\delta_*$.
\begin{enumerate}
\item The operator $A_e^{\mu,\eps}$ generates a bounded, strongly stable
semigroup $T_e^{\mu,\eps}(t)$ on $\mathcal H_e$. 
For each fixed $\eps$, there is a constant $C_\eps$, independent of $\mu$, such that
\begin{equation}
\label{eq:mainstability}
\begin{aligned}
&i\R\subset\rho(A_e^{\mu,\eps}),\qquad
\|R(i\beta,A_e^{\mu,\eps})\|\le C_\eps(1+|\beta|^2),\\
&\sup_{t\ge0}\|T_e^{\mu,\eps}(t)\|\le C_\eps,\qquad
\|T_e^{\mu,\eps}(t)(A_e^{\mu,\eps})^{-1}\|
\le C_\eps(1+t)^{-1/2}.
\end{aligned}
\end{equation}
\item For every channel quadruple in~\eqref{eq:channelclass}, every
$p_0\in\C^d$, and every $X_0\in\mathcal H_e$, the closed-loop system
has a unique global energy
solution. There is a zero-error trajectory
$X_{\rm ss}^\mu(t)$, depending on the channel, $p_0$, and the fixed
controller, such that
\begin{equation}
\label{eq:energysolution}
X(t)=X_{\rm ss}^\mu(t)+T_e^{\mu,\eps}(t)
\bigl(X_0-X_{\rm ss}^\mu(0)\bigr).
\end{equation}
In particular,
\begin{equation}
\label{eq:regulation}
\|X(t)-X_{\rm ss}^\mu(t)\|_{\mathcal H_e}\longrightarrow0,
\qquad
\|e(\cdot,t)\|_{H^{1/2}(\Gamma_1)}\longrightarrow0.
\end{equation}
\item
If the initial deviation $\xi_0:=X_0-X_{\rm ss}^\mu(0)\in D(A_e^{\mu,\eps})$, then
$$
\|X(t)-X_{\rm ss}^\mu(t)\|_{\mathcal H_e} +\|e(\cdot,t)\|_{H^{1/2}(\Gamma_1)}
 \leq C_\eps(1+t)^{-1/2} \|\xi_0\|_{D(A_e^{\mu,\eps})}.
$$
For general energy data only convergence is asserted.
\item If $p_0=0$, the exogenous signal vanishes and $X_{\rm ss}^\mu\equiv0$ by~\eqref{eq:zerotrajectory}, and
the closed loop reduces to $X(t)=T_e^{\mu,\eps}(t)X_0$. In this case it is
polynomially stable of degree $2$ in the sense of \cite{BorichevTomilov2010},
with the rates of~(iii), and no optimality of the exponent $2$ is claimed
(Lemma~\ref{lem:noexp} only gives $\|R(i\beta_n,A_e^{\mu,\eps})\|\ge c\beta_n$).
\end{enumerate}
The controller and $\delta_*$ are independent of the channel
quadruple and of the actual coefficients $q_1,h$.
\end{theorem}

The nominal regulation result is the case $\mu=\mu_0$ of this theorem.
Thus no second proof is needed for arbitrary changes of the four channel
coefficients on the nominal plant. We prove the theorem in the next three
subsections: first the bounded realization, then homogeneous stability,
and finally the zero-error trajectory.

\begin{remark}\label{rem:approx}
The nearest antecedent is \cite{HumalojaKurulaPaunonen2019}. That paper extends the
internal model principle to boundary control systems with boundary observation and
shows that a robust controller for a plant with an infinite-dimensional output space
must itself be infinite-dimensional. For the wave equation on an annulus with force
control and velocity observation, it therefore constructs a finite-dimensional
controller that regulates approximately, with a residual proportional to
$\delta\|v_0\|^2$ and an integral bound on the error. Its exact controller is set on
a port where the transfer admits a bounded inverse, a requirement that the
$L^2(\Gamma_1)$ velocity port does not meet. The present design differs on both
counts. The port is the Sobolev pair $H^{-1/2}(\Gamma_1)\times H^{1/2}(\Gamma_1)$,
on which $P_\mu(i\omega_k)$ is an isomorphism rather than a compact operator. The
internal model is kept infinite-dimensional, with one chain of length $m_k$ per
exogenous frequency, and it is realized through a bounded input operator. Exact
regulation then follows pointwise in $H^{1/2}(\Gamma_1)$ for every finite-energy
initial state, and no residual term appears.
\end{remark}

\subsection{Bounded realization of the controller}
\label{sec:boundedrealization}

For a classical solution with $p(t)=0$, we put \vspace{-1mm}
\begin{equation}
\label{eq:etatransform}
\eta(\cdot,t)=\theta(\cdot,t)-\tau_1w(\cdot,t).
\end{equation}
Then $u_s=-c_1\tau_1w+c_2\eta+\chi$ and
$\partial_t\eta=-c_2\eta-\tau_1v$. Hence the plant and this boundary
state have the action of $A_{\mu,\max}$ with boundary defect $\chi$.
Introduce
$$
L_\mu=R(-a,A_{\mu,-1})B_\mu.
$$
If $x_T=(w,v,\eta)$, use the change of variables
\begin{equation}
\label{eq:actuatortransform}
x_T(t)=\xi_a(t)+L_\mu\chi(\cdot,t),\qquad
x_a(t)=(\xi_a(t),\chi(\cdot,t)).
\end{equation}
On $\mathcal H_T\times H^{-1/2}(\Gamma_1)$, we define
\begin{equation}
\label{eq:actuatorrealization}
\begin{aligned}
A_a^\mu&=A_\mu\oplus(-aI), \qquad 
D(A_a^\mu)=D(A_\mu)\times H^{-1/2}(\Gamma_1),\\
B_a^\mu u&=(-aL_\mu u,au),\qquad
C_a^\mu(\xi_a,\chi)=C(\xi_a+L_\mu\chi).
\end{aligned}
\end{equation}
Here and below all product inner products are fixed orthogonal product
inner products. Since $a\ne b$, we have $-b\in\rho(A_a^\mu)$, with a common resolvent bound.

For the sensor take
\begin{equation}
\label{eq:sensortransform}
\begin{aligned}
Q_{\mu,1}&=-bC_a^\mu R(-b,A_a^\mu),&
Q_{\mu,2}&=b^2C_a^\mu R(-b,A_a^\mu)^2,\\
s_j(\cdot,t)&=\rho_j(\cdot,t)+Q_{\mu,j}x_a(t),&&j=1,2.
\end{aligned}
\end{equation}
The resulting filtered state space and operators are
\begin{equation}
\label{eq:filteredrealization}
\begin{aligned}
\mathcal H_f&=\mathcal H_T\times H^{-1/2}(\Gamma_1)
\times [H^{1/2}(\Gamma_1)]^2,\\
A_f^\mu&=A_a^\mu\oplus F_b,\qquad
D(A_f^\mu)=D(A_a^\mu)\times [H^{1/2}(\Gamma_1)]^2,\\
F_b(\rho_1,\rho_2)&=(-b\rho_1,b\rho_1-b\rho_2),\\
B_f^\mu u&=(B_a^\mu u,-Q_{\mu,1}B_a^\mu u,-Q_{\mu,2}B_a^\mu u),\\
C_f^\mu(x_a,\rho_1,\rho_2)&=Q_{\mu,2}x_a+\rho_2.
\end{aligned}
\end{equation}

\begin{proposition}
\label{prop:realization}
The changes of variables~\eqref{eq:etatransform},
\eqref{eq:actuatortransform}, and~\eqref{eq:sensortransform} define a
bounded isomorphism
$T_\mu:\mathcal H_e\longrightarrow\mathcal H_f\times [H^{1/2}(\Gamma_1)]^m$, given by
$$
\begin{array}{l}
T_\mu(w,v,\theta,s_1,s_2,z,\chi)=\bigl(w-(L_\mu\chi)_1,\
   v-(L_\mu\chi)_2,\ \theta-\tau_1w-(L_\mu\chi)_3,\\ \hspace{4.2cm} \chi,\
 s_1-Q_{\mu,1}x_a,\ s_2-Q_{\mu,2}x_a,\ z\bigr).\end{array}$$
whose norm and inverse norm are bounded independently of $\mu$.
They map $D(A_e^{\mu,\eps})$ bijectively onto
$D(A_f^\mu)\times [H^{1/2}(\Gamma_1)]^m$, and
\begin{equation}
\label{eq:filteredsimilarity}
T_\mu A_e^{\mu,\eps}T_\mu^{-1}
=\begin{pmatrix}A_f^\mu&B_f^\mu K^\eps\\G_2C_f^\mu&G_1\end{pmatrix}
=:A_c^{\mu,\eps}.
\end{equation}
Moreover,
\begin{equation}\label{eq:filterregularity}
\begin{aligned}
&B_f^\mu\in\mathcal L(H^{-1/2}(\Gamma_1),\mathcal H_f),\qquad
(C_f^\mu)^*\in\mathcal L(H^{1/2}(\Gamma_1),D(((A_f^\mu)^*)^2)),\\
&\sup_\mu(\|B_f^\mu\|+\|C_f^\mu\|
+\|((A_f^\mu)^*)^2(C_f^\mu)^*\|)<\infty.
\end{aligned}
\end{equation}
The operator $A_f^\mu$ generates a $C_0$-semigroup $e^{A_f^\mu t}$ which is uniformly bounded, and
\begin{equation}
\label{eq:filteredbounds}
i\R\subset\rho(A_f^\mu),\qquad
\|R(i\beta,A_f^\mu)\|\le C(1+|\beta|^2).
\end{equation}
Their transfer functions are those in~\eqref{eq:filteredtransfer}.
\end{proposition}

\begin{proof}
We first prove \eqref{eq:filteredsimilarity}
  by proving $\frac{d}{dt}T_\mu(w,v,\theta,s_1,s_2,z,\chi)=A_c^{\mu,\eps}T_\mu(w,$ $v,\theta,s_1,s_2,z,\chi)$.
Write $L_\mu r=(W_r,V_r,\eta_r)$. At $\lambda=-a$ the frequency equations give \vspace{-1mm}
$$
V_r=-aW_r,\quad \eta_r=\frac{a}{c_2-a}\tau_1W_r,\quad
(\Delta-h-a^2)W_r=0, \vspace{-1mm}
$$
with $\partial_\nu W_r+q_1\tau_0W_r=0$ on $\Gamma_0$, and
$\partial_\nu W_r+c_1\tau_1W_r-c_2\eta_r=r$ on $\Gamma_1$.
For $X=(w,v,\theta,s_1,s_2,z,\chi)\in D(A_e^{\mu,\eps})$, by \eqref{eq:etatransform}, one has
$\eta=\theta-\tau_1w$.   The $\Gamma_1$ condition
of $D(A_e^{\mu,\eps})$ becomes
$
\partial_\nu w+c_1\tau_1 w-c_2\eta=\chi,
$ 
which is the same defect as that of $L_\mu\chi$ by $\partial_\nu W_r+c_1\tau_1W_r-c_2\eta_r=r$.
Therefore, from $x_T=(w,v,\eta)$ and \eqref{eq:actuatortransform}, we know that
$
\xi_a=x_T-L_\mu\chi
$ 
satisfies the homogeneous $\Gamma_1$ condition
$\partial_\nu\xi_{a,1}+c_1\tau_1\xi_{a,1}-c_2\xi_{a,3}=0$.
This, together with $w\in H^1_\Delta(\Omega), v\in H^1(\Omega)$, implies
\begin{equation}
\xi_a\in D(A_\mu),\qquad x_a:=(\xi_a,\chi)\in D(A_a^\mu)=D(A_\mu)
\times H^{-1/2}(\Gamma_1).
\end{equation}
The inverse map $x_a\mapsto x_T=\xi_a+L_\mu\chi$ is bounded by the common bound
$\sup_\mu\|L_\mu\|<\infty$ in \eqref{eq:filterpoles}.
The changes of variables \eqref{eq:etatransform} and \eqref{eq:actuatortransform} act as the identity on
$s_1,s_2,z$. They map $D(A_e^{\mu,\varepsilon})$ bijectively onto
$D(A^\mu_a)\times Y_+^2\times Y_+^m$, where the $U_-$ state $\chi$ is already the second factor of
$D(A^\mu_a)=D(A_\mu)\times U_-$.
The corresponding energy-space bijection $\mathcal H_e\leftrightarrow \mathcal H_T\times U_-\times Y_+^2\times Y_+^m$ has uniformly bounded maps.

Differentiate $\xi_a=x_T-L_\mu\chi$ along classical solutions.  By
\eqref{eq:inputidentity} with defect $\chi$, $\dot x_T=A_{\mu,max}x_T=A_{\mu,-1}x_T+B_\mu\chi$,
and by \eqref{eq:Jphysicalcontroller}, $\dot\chi=-a\chi+au_c$.
Combining this with the identity $(A_{\mu,-1}+aI)L_\mu=-B_\mu$, we obtain
$$
\begin{aligned}
\dot\xi_a
&=\dot x_T-L_\mu\dot\chi
=A_{\mu,-1}(\xi_a+L_\mu\chi)+B_\mu\chi-L_\mu(-a\chi+au_c)\\
&=A_{\mu,-1}\xi_a+\bigl(A_{\mu,-1}L_\mu+B_\mu\bigr)\chi+aL_\mu\chi-aL_\mu u_c\\
&=A_{\mu,-1}\xi_a+\bigl(-aL_\mu\bigr)\chi+aL_\mu\chi-aL_\mu u_c
=A_\mu\xi_a-aL_\mu u_c ,
\end{aligned}
$$
where $A_{\mu,-1}\xi_a=A_\mu\xi_a$ for $\xi_a\in D(A_\mu)$ is used.
This gives
\begin{equation}\label{eq:xa}
\dot x_a=\bigl(A_\mu\xi_a-aL_\mu u_c,\ -a\chi+au_c\bigr)
=A_a^\mu x_a+B_a^\mu u_c ,
\end{equation}
with \eqref{eq:actuatorrealization}, $A_a^\mu=A_\mu\oplus(-aI),\;
D(A_a^\mu)=D(A_\mu)\times H^{-1/2}(\Gamma_1),
\;
B_a^\mu u=\bigl(-aL_\mu u,\ au\bigr)$,
and the transformed output
\begin{equation}
C_a^\mu(x_a)=C(\xi_a+L_\mu\chi)=C(x_T)=\tau_1 w .
\end{equation}
This verifies all signs in \eqref{eq:actuatorrealization}.

It is seen from the identity $R(-b,A_a^\mu)(A_a^\mu+bI)=-I$ that
the bounded operators in~\eqref{eq:sensortransform} satisfy
 $Q_{\mu,1}(A_a^\mu+bI)=bC_a^\mu$, $Q_{\mu,2}(A_a^\mu+bI)=bQ_{\mu,1}$ on $D(A_a^\mu)$, which gives
$Q_{\mu,1}A_a^\mu=bC_a^\mu-bQ_{\mu,1}$, $Q_{\mu,2}A_a^\mu=bQ_{\mu,1}-bQ_{\mu,2}$
Substitution into the two sensor equations gives
$$
\dot\rho_1=-b\rho_1-Q_{\mu,1}B_a^\mu u_c,\qquad
\dot\rho_2=b\rho_1-b\rho_2-Q_{\mu,2}B_a^\mu u_c.
$$
The output is $s_2=Q_{\mu,2}x_a+\rho_2$. This proves
\eqref{eq:filteredrealization}. The sensor change and its inverse leave
$x_a$ unchanged and add bounded functions to the unconstrained sensor
components. Hence they preserve the displayed product domain.
Together with~\eqref{eq:etatransform}, these calculations establish
\eqref{eq:filteredsimilarity} on the full domains.

Taking $\lambda=-a$ in\eqref{eq:inputresolvent} gives $L_\mu=L_{\mu,*}+(1+a)R(-a,A_\mu)L_{\mu,*}$,
which, jointly with \eqref{eq:filterpoles}, yields $L_\mu:H^{-1/2}(\Gamma_1)\to\mathcal H_T$ and $\sup_{\mu}\|{L_\mu}\|<\infty$.
Combining this with the definition of $B_a^\mu$ in \eqref{eq:actuatorrealization}, we know that $\sup_{\mu}\|B_a^\mu\|<\infty$. 

By \eqref{eq:filterpoles} and $A_a^\mu=A_\mu\oplus(-aI)$, we have $-b\in\rho(A_a^\mu)$ and $\sup_\mu\bigl(\|R(-b,A_a^\mu)\|+\|R(-b,A_a^\mu)\|^2\bigr)<\infty$.
By the trace theorem and $\sup_{\mu}\norm{L_\mu}<\infty$, we have
$
\|{C_a^\mu(x_a)}\|_{H^{1/2}(\Go)}
$ $=\|{\tau_1(\xi_{a,1}+(L_\mu\chi)_1)}\|_{H^{1/2}(\Go)}
\leq C_1(\|{\xi_a}\|_{\mathcal H_T}+\|{\chi}\|_{H^{-1/2}(\Go)}),
$
for some $C_1$ independent of $\mu$.
From these facts and \eqref{eq:sensortransform}, it follows that
the operators $Q_{\mu,j}$, $j=1,2$ are bounded from $\mathcal H_T\times H^{-1/2}(\Go)$ to $H^{1/2}(\Go)$,
which, jointly with \eqref{eq:filteredrealization} and $\sup_{\mu}\|B_a^\mu\|<\infty$,
 gives $B_f^\mu\in\mathcal L(H^{-1/2}(\Go),\mathcal H_f)$,
$C_f^\mu\in\mathcal L(\mathcal H_f,Y_+)$ with $\sup_{\mu}(\|B_f^\mu\|+\|C_f^\mu\|)<\infty$.

From \eqref{eq:sensortransform} and \eqref{eq:filteredrealization}, the adjoint output operator can be calculated to be
$(C_f^\mu)^*y=(Q_{\mu,2}^*y,0,y)$ for $y\in H^{1/2}(\Go)$, $Q_{\mu,2}^*=b^2R(-b,(A_a^\mu)^*)^2(C_a^\mu)^*$.
Since $F_b$ is bounded, so is $F_b^*$. By $A_f^\mu=A_a^\mu\oplus F_b$, we have
$D(((A_f^\mu)^*)^2)=D(((A_a^\mu)^*)^2)\times H^{1/2}(\Gamma_1)^2$.
From the identity
$((A_a^\mu)^*)^2R(-b,(A_a^\mu)^*)^2=\bigl(I+bR(-b,(A_a^\mu)^*)\bigr)^2$,
we have that for $y\in H^{1/2}(\Go)$, $((A_f^\mu)^*)^2(C_f^\mu)^*y=(b^2(I+bR(-b,(A_a^\mu)^*))^2(C_a^\mu)^*y, (F_b^*)^2(0,y))$, and thus
$$
\begin{aligned}
\|{((A_f^\mu)^*)^2(C_f^\mu)^*y}\|_{\mathcal H_f}
\leq\|{((A_a^\mu)^*)^2Q^*_{\mu,2}y}\|_{\mathcal H_T\times H^{-1/2}(\Gamma_1)}+\|{(F_b^*)^2(0,y)}\|_{[H^{1/2}(\Gamma_1)]^2}\\
\leq b^2\|{\big(I+bR(-b,(A_a^\mu)^*)\big)^2(C_a^\mu)^*y}\|_{\mathcal H_T\times H^{-1/2}(\Gamma_1)}+\norm{F_b^*}^2\norm{y}_{H^{1/2}(\Go)}\\
\hspace{0cm}\leq C_2\norm{(C_a^\mu)^*y}_{\mathcal H_T\times H^{-1/2}(\Gamma_1)}+\norm{F_b^*}^2\norm{y}_{H^{1/2}(\Go)}\leq C_3\norm{y}_{H^{1/2}(\Go)},
\end{aligned}
$$ 
with $C_2,C_3$ independent of $\mu$ by the uniform resolvent bounds
and the uniform bound on $(C_a^\mu)^*$ (consequence of the trace bound
above).  Therefore
\begin{equation}
(C_f^\mu)^*\in\mathcal L(H^{1/2}(\Gamma_1),D(((A_f^\mu)^*)^2)),
\quad
\sup_{\mu}\|{((A_f^\mu)^*)^2(C_f^\mu)^*}\|<\infty ,
\end{equation}
which is the second-order graph bound of \eqref{eq:filterregularity}.

The direct-sum decomposition $A_f^\mu=A_\mu\oplus(-aI)\oplus F_b$,
together with \eqref{eq:templatebounds} and $\|e^{tF_b}\|\leq e^{bt}(1+bt)$, gives a uniform bound on $e^{A_f^\mu t}$.
Applying the resolvent formula for this direct sum and using \eqref{eq:templatebounds}
in Lemma \ref{lem:uniformtemplate} yields \eqref{eq:filteredbounds}.

Finally, the transfer function of the three cascaded systems is
$h_s(\lambda)P_\mu(\lambda)h_a(\lambda)$ wherever the resolvents and scalar factors are
defined, in particular at all target frequencies.

Since by \eqref{eq:targettransfers} and \eqref{eq:simplegains},
$\Big(\begin{smallmatrix}0& B_f^\mu K_\varepsilon\\ G_2C_f^\mu&0\end{smallmatrix}\Big)$ is bounded,
$A_c^{\mu,\eps}$ is a bounded perturbation of the generator $\operatorname{diag}(A_f^\mu ,G_1)$ ($G_1$ is bounded as well).
By the bounded perturbation theorem \cite[Page 158]{KEnglebook}, $A_c^{\mu,\eps}$ generates a $C_0$-semigroup, by the similarity
\eqref{eq:filteredsimilarity} so does $A_e^{\mu,\eps}$.
\end{proof}

\begin{remark}
The word ``bounded'' in Proposition \ref{prop:realization} refers to the
state-space boundedness of the input operator $B_f^\mu$ in \eqref{eq:filterregularity},
not to the size of the low-gain parameter $\varepsilon$. Before the
transformation, the control channel from $u_c=K^\varepsilon z$ reaches
the plant through the boundary defect $\chi$ (cf.\ \eqref{eq:roughinput}-\eqref{eq:inputresolvent}) and
is therefore unbounded. After the transformation,
$B_f^\mu\in\mathcal L(U_-,\mathcal H_f)$ is bounded as a state-space
operator.
\end{remark}

\subsection{Tracking error convergence}
\label{sec:regulationproof}

We construct a zero-error trajectory and complete the proof of
Theorem~\ref{thm:robustregulation}. Fix $\eps>0$ as in the theorem and
suppress its dependence in the notation of $\Sigma_\mu$ and
$X_{\rm ss}^\mu$. For the $j$th column of the block $(k,\ell)$, denote
the channel profiles by $G_{k,\ell,j}$, $M_{1,k,\ell,j}$,
$M_{2,k,\ell,j}$, and $N_{k,\ell,j}$, and put
$W_{\mu,k,\ell,0}=W_{\mu,k,\ell,-1}=0$.
Lemma~\ref{lem:frequencyproblems} gives successively unique
$W_{\mu,k,\ell,j}\in H^1_\Delta(\Omega)$ satisfying
\begin{equation}\label{eq:regulatorchain}
\left\{
\begin{array}{ll}
(\Delta_x-h(x)+\omega_k^2)W_{\mu,k,\ell,j}(x)
=-G_{k,\ell,j}(x)+2i\omega_kW_{\mu,k,\ell,j-1}(x)\\
\hspace{5.1cm}
+W_{\mu,k,\ell,j-2}(x),
& x\in\Omega,\\[1mm]
\partial_\nu W_{\mu,k,\ell,j}(\zeta)
+q_1(\zeta)(\tau_0W_{\mu,k,\ell,j})(\zeta)
=M_{1,k,\ell,j}(\zeta),
& \zeta\in\Gamma_0,\\[1mm]
(\tau_1W_{\mu,k,\ell,j})(\zeta)
=N_{k,\ell,j}(\zeta),
& \zeta\in\Gamma_1.
\end{array}
\right.
\end{equation}
for $1\le j\le m_{k,\ell}$, solved upwards from $j=1$. Indeed, the interior right-hand side is in
$L^2(\Omega)$ at each step. Define
\begin{equation}\label{eq:steadyinput}
U_{\mu,k,\ell,j}
=\partial_\nu W_{\mu,k,\ell,j}|_{\Gamma_1}-M_{2,k,\ell,j},
\qquad
\Gamma_\mu=(U_{\mu,k,\ell,j})_{k,\ell,j}.
\end{equation}
Then $\Gamma_\mu\in\mathcal L(\C^d,H^{-1/2}(\Gamma_1))$.

To account for the actuator dynamics, set
\begin{equation}
\label{eq:actuatorsteady}
\widehat\Gamma_\mu
=\Gamma_\mu h_a(S)^{-1}
=a^{-1}\Gamma_\mu(S+aI),
\quad
\Gamma_\mu S=-a\Gamma_\mu+a\widehat\Gamma_\mu,
\end{equation}
where $h_a(S)$ is invertible since $-a\notin\sigma(S)$.
For a fixed $(k,\ell)$ write $K_r=K_{k,r}^\eps$ and let
$\widehat U_j$ denote the corresponding columns of
$\widehat\Gamma_\mu$. Since $K_1:Y_+\to U_-$ is an isomorphism, define
\begin{equation}\label{eq:steadymodelrecursion}
\phi_1=K_1^{-1}\widehat U_1,\qquad
\phi_j=K_1^{-1}\Big(
\widehat U_j-\sum_{r=2}^jK_r\phi_{j-r+1}\Big),
\quad 2\le j\le m_{k,\ell},
\end{equation}
and
$$
\Sigma_{\mu,k,\ell}e_j
=(\phi_j,\phi_{j-1},\ldots,\phi_1,0,\ldots,0)^{\mathsf T}\in H^{1/2}(\Gamma_1;\C^{m_k}).
$$
Then
$$
N_{m_k}\Sigma_{\mu,k,\ell}
=\Sigma_{\mu,k,\ell}N_{m_{k,\ell}},
\qquad
(K_1,\ldots,K_{m_k})\Sigma_{\mu,k,\ell}
=(\widehat U_1,\ldots,\widehat U_{m_{k,\ell}}).
$$
Assembling these maps over all $(k,\ell)$ gives
$\Sigma_\mu:\C^d\to [H^{1/2}(\Gamma_1)]^m$ with
\begin{equation}\label{eq:steadyidentities}
G_1\Sigma_\mu=\Sigma_\mu S,\qquad
K^\eps\Sigma_\mu=\widehat\Gamma_\mu.
\end{equation}

For $p(t)=e^{St}p_0$, define
\begin{equation}
\label{eq:zerotrajectory}
\begin{aligned}
w_{\rm ss}^\mu(x,t)
&=\sum_{k,\ell,j}
W_{\mu,k,\ell,j}(x)p_{k,\ell,j}(t),
&
v_{\rm ss}^\mu(\cdot,t)
&=\partial_tw_{\rm ss}^\mu(\cdot,t),\\
z_{\rm ss}^\mu(\cdot,t)
&=\Sigma_\mu p(t),
&
\chi_{\rm ss}^\mu(\cdot,t)
&=\Gamma_\mu p(t),\\
\theta_{\rm ss}^\mu(\cdot,t)&=0,
&
s_{1,\rm ss}^\mu(\cdot,t)
&=s_{2,\rm ss}^\mu(\cdot,t)=0 .
\end{aligned}
\end{equation}
Since
$J_j(i\omega)^2=-\omega^2I+2i\omega N_j+N_j^2$,
\eqref{eq:regulatorchain} verifies the wave equation and boundary
conditions, while
$$
\tau_1w_{\rm ss}^\mu(\cdot,t)=N_{\rm ref}p(t).
$$
Hence the regulation error is identically zero on this trajectory.
Equations~\eqref{eq:actuatorsteady}--\eqref{eq:steadyidentities} verify
the internal-model and actuator equations, and the control law gives
$u_{s,\rm ss}^\mu=\Gamma_\mu p(t)$. Since only finitely many profiles
are involved, $X_{\rm ss}^\mu(t)$ has finite energy for every finite
$t$.

\begin{proof}
[Completion of the proof of Theorem~\ref{thm:robustregulation}]
Part~(i) follows from Proposition~\ref{prop:closedloopstability}.
Subtracting the zero-error trajectory transforms the forced closed loop
into the homogeneous system generated by $A_e^{\mu,\eps}$. Consequently
the compatible initial set is
$X_{\rm ss}^\mu(0)+D(A_e^{\mu,\eps})$, and, for $\xi_0\in D(A_e^{\mu,\eps})$,
$X(t)=X_{\rm ss}^\mu(t)+T_e^{\mu,\eps}(t)\xi_0$.

For arbitrary $X_0\in\mathcal H_e$, density of
$D(A_e^{\mu,\eps})$ and boundedness of $T_e^{\mu,\eps}(t)$ on finite
time intervals extend this formula uniquely to
$$
X(t)=X_{\rm ss}^\mu(t)
+T_e^{\mu,\eps}(t)
(X_0-X_{\rm ss}^\mu(0)),
$$
which is the energy solution in~\eqref{eq:energysolution}.
Strong stability of $T_e^{\mu,\eps}(t)$ gives
$
X(t)-X_{\rm ss}^\mu(t)\longrightarrow0\quad\text{in }\mathcal H_e.
$
Since
$e(\cdot,t)=\tau_1(w(\cdot,t)-w_{\rm ss}^\mu(\cdot,t))$
and $\tau_1:H^1(\Omega)\to H^{1/2}(\Gamma_1)$ is continuous,
\eqref{eq:regulation} follows for the original, unfiltered error. If $\xi_0\in D(A_e^{\mu,\eps})$, then~\eqref{eq:mainstability} and the
trace continuity give
$$
\|X(t)-X_{\rm ss}^\mu(t)\|_{\mathcal H_e}
+\|e(\cdot,t)\|_{H^{1/2}(\Gamma_1)}
\le C_\eps(1+t)^{-1/2}
\|\xi_0\|_{D(A_e^{\mu,\eps})}.
$$
For general energy data only convergence is asserted. Nontrivial Jordan
blocks may cause polynomial growth of $p(t)$ and $X_{\rm ss}^\mu(t)$,
which is compatible with boundedness of the homogeneous semigroup.

Part~(iv) is a restatement of (ii) and (iii) for $p_0=0$: by~\eqref{eq:zerotrajectory}
the zero-error trajectory vanishes, so $X(t)=T_e^{\mu,\eps}(t)X_0$ and the
estimates of~(iii) apply to $X_0$ itself. No optimality of the exponent is claimed.
\end{proof}

For real-valued systems, impose conjugate symmetry on the frequencies,
Jordan data, and channel columns, and use the same real Hurwitz polynomial
for each pair $\pm\omega$. Since
$P_f^{\mu_0}(\overline\lambda)=\overline{P_f^{\mu_0}(\lambda)},$
the gains are conjugate (and real at zero frequency), so restriction to
the conjugation-invariant subspace yields a real controller. The result
is local in the Robin and potential coefficients and concerns a fixed
finite frequency set.

\appendix
\section{Proofs of the uniform stability estimates}
\label{app:technical}

\subsection{Uniform estimates for the perturbed boundary system}
\label{app:uniformtemplate}

\begin{proof}[Proof of Lemma~\ref{lem:uniformtemplate}]
By the joint trace theorem \cite[Section~1.5.1, pp.~37--38]{Grisvard1985},
there is a real $\Phi_\mu\in W^{2,p_b}(\Omega)$, supported away from
$\Gamma_1$, such that
\begin{equation}
\label{eq:collarlifting}
\Phi_\mu|_{\Gamma_0}=0,
\qquad
\partial_\nu\Phi_\mu|_{\Gamma_0}=q_1-q,
\qquad
\|\Phi_\mu\|_{W^{2,p_b}(\Omega)}
\le C\|q_1-q\|_{\mathcal Q_b}.
\end{equation}
Set $m_\mu=e^{\Phi_\mu}$.
Since $p_b>n\ge2$, one has $p_b>2$. Set $r_b=\frac{2p_b}{p_b-2}$, so that $1/2=1/p_b+1/r_b$.
By $H^1(\Omega)\hookrightarrow L^{r_b}(\Omega)$,
$\|(\Delta m_\mu)w\|_{L^2}\le\|\Delta m_\mu\|_{p_b}\|w\|_{r_b}\le C\|\Delta m_\mu\|_{p_b}\|w\|_{H^1(\Omega)}$ for some $C>0$,
we know that multiplication
by $m_\mu^{\pm1}$ is uniformly bounded with respect to $\mu$ on $H^1(\Omega)$ and $H^1_\Delta(\Omega)$.
Green's identity gives, for every $w\in H^1_\Delta(\Omega)$,
\begin{equation}
\label{eq:normalproduct}
\partial_\nu(m_\mu w)=m_\mu\partial_\nu w
+(\partial_\nu m_\mu)\tau w
\quad\text{in }H^{-1/2}(\partial\Omega).
\end{equation}

Define \vspace{-1mm}
$$
\mathcal M_\mu^D(w,v)=(m_\mu w,m_\mu v),
\qquad
\mathcal M_\mu^T(w,v,\eta)=(m_\mu w,m_\mu v,\eta).
$$
These similarities and their inverses are uniformly bounded. Since
$m_\mu=1$, $\partial_\nu m_\mu=q_1-q$ on $\Gamma_0$, and $m_\mu=1$, $\partial_\nu m_\mu=0$
near $\Gamma_1$, it follows from \eqref{eq:normalproduct} that 
$\mathcal M_\mu^D D(A_{D,\mu})=D(A_{D,\mu_0}),
\mathcal M_\mu^T D(A_\mu)=D(A_{\mu_0}).$
Moreover, \vspace{-1mm}
\begin{equation}
\label{eq:interiorperturbation}
\begin{aligned}
m_\mu(\Delta-h)m_\mu^{-1}w&=\Delta w+E_\mu w,\\
E_\mu w&=-2\nabla\Phi_\mu\cdot\nabla w
+(|\nabla\Phi_\mu|^2-\Delta\Phi_\mu-h)w,\\
\|E_\mu\|_{\mathcal L(H^1(\Omega),L^2(\Omega))}&\le C\delta_\mu.
\end{aligned}
\end{equation}
Let
$\mathcal E_\mu^D(w,v)=(0,E_\mu w)$, $\mathcal E_\mu^T(w,v,\eta)=(0,E_\mu w,0)$.
Then \vspace{-1mm}
\begin{equation}
\label{eq:generatorconjugacy}
\mathcal M_\mu^D A_{D,\mu}(\mathcal M_\mu^D)^{-1}
=A_{D,\mu_0}+\mathcal E_\mu^D,
\qquad
\mathcal M_\mu^T A_\mu(\mathcal M_\mu^T)^{-1}
=A_{\mu_0}+\mathcal E_\mu^T,
\end{equation}
where
$
\|\mathcal E_\mu^D\|_{\mathcal L(H^1\times L^2)}
+\|\mathcal E_\mu^T\|_{\mathcal L(\mathcal H_T)}
\leq C\delta_\mu.
$
By Proposition~\ref{prop:AT}, the bounded perturbation theorem \cite[Page 158]{KEnglebook},
and
$\mathcal A_T=A_{\mu_0}$, we have that $A_{\mu_0}+\mathcal E_\mu^T$ generates a $C_0$-semigroup on $\mathcal H_T$,
which, jointly with \eqref{eq:generatorconjugacy} and similar semigroup \cite[Page 43]{KEnglebook},
implies that  $A_{\mu}$ generates a $C_0$-semigroup on $\mathcal H_T$.

For $\mu=\mu_0$, by Assumption~\ref{ass:BLRGCC} and
\cite[Theorem~5.5 and Proposition~5.3]{BLR1992}, we obtain
$\|e^{tA_{D,\mu_0}}\|\le M_{\mathrm{s}}e^{-\gamma_0t}$, for  $t\geq0$.
By the bounded perturbation theorem \cite[Page 158]{KEnglebook} again, we obtain \vspace{-1mm}
$$
\|e^{t(A_{D,\mu_0}+\mathcal E_\mu^D)}\|
\le M_{\mathrm{s}}e^{-(\gamma_0-M_{\mathrm{s}}\|\mathcal E_\mu^D\|)t}.
$$
After reducing $\delta_0$ so that
$M_{\mathrm{s}}\|\mathcal E_\mu^D\|\le\gamma_0/2$, $q_1\ge q/2$, and
$\|h\|_\infty\le\kappa/2$, the common multiplier bounds prove \eqref{eq:dampeddecay}.

The energy~\eqref{eq:templateenergy} is uniformly equivalent to the fixed
norm. Green's identity gives \vspace{-1mm}
\begin{equation}
\label{eq:familydissipation}
\operatorname{Re}\langle A_\mu(w,v,\eta),(w,v,\eta)\rangle_\mu
=-c_2^2\|\eta\|_{L^2(\Gamma_1)}^2,
\end{equation}
where the real, time-independent potential term $h(x)$ cancels in the energy identity.
Thus $A_\mu$ generates a contraction semigroup in the energy norm and a uniformly bounded semigroup in the fixed norm.

It remains to prove the quadratic resolvent estimate. On $H^1(\Omega)\times L^2(\Omega)$, we define
$$
\begin{aligned}
L_b^\mu(w,v)&=(v,\Delta w-hw),\\
D(L_b^\mu)&=\{(w,v)\in H^1_\Delta(\Omega)\times H^1(\Omega):
\partial_\nu w+q_1\tau_0w=0\text{ on }\Gamma_0\},\\
B_b(w,v)&=\partial_\nu w|_{\Gamma_1}+c_1\tau_1w,
\qquad
C_b(w,v)=\tau_1v.
\end{aligned}
$$
It is easy to verify that the graph norm of the operator $L_b^\mu$ is uniformly
equivalent to $\|w\|_{H^1_\Delta}+\|v\|_{H^1}$ with respect to $\mu$.
By the trace theorem, $B_b$ and $C_b$ have common graph bounds.
The restriction of $L_b^\mu$ to $\ker B_b$ is the conservative wave generator
associated with the positive self-adjoint Robin operator $-\Delta+h$
and therefore generates a unitary group in $H^1(\Omega)\times L^2(\Omega)$.

A uniformly bounded right inverse of $B_b$ is $r\mapsto(W_r,0)$, where \vspace{-2mm}
$$
(1-\Delta+h)W_r=0,
\quad
\partial_\nu W_r+q_1\tau_0W_r=0\text{ on }\Gamma_0,
\quad
\partial_\nu W_r+c_1\tau_1W_r=r\text{ on }\Gamma_1.
$$
Coercivity and $\Delta W_r=(1+h)W_r$ give
$\|W_r\|_{H^1_\Delta}\le C\|r\|_{H^{-1/2}}$.
Let $\langle\cdot,\cdot\rangle_{\mu,w}$ denote the inner product 
obtained from \eqref{eq:templateenergy} by dropping the $\eta$ component.
Green's identity yields \vspace{-1mm}
$$
\operatorname{Re}\langle L_b^\mu(w,v),(w,v)\rangle_{\mu,\mathrm w}
=\operatorname{Re}\langle B_b(w,v),C_b(w,v)\rangle_{H^{-1/2},H^{1/2}}.
$$
Thus the conjugate-dual hypotheses of
\cite[Theorem~3.8 and Remark~3.11]{NicaisePaunonenSeifert2025} hold, with $G_1=B_b$, $K_1=C_b$,
$J=\iota_+$ and $Q=a_*I$, so that $J^*QJ=a_*\jmath_0\iota_+$ is exactly the damping entering
\eqref{eq:dampedoperator}, where $\langle\jmath_0u,y\rangle=(u,\iota_+y)_{L^2}$. Since
$\operatorname{Re}Q\ge a_*I$, \cite[Proposition~2.6(c)]{NicaisePaunonenSeifert2025} with $c=a_*$ gives \vspace{-1mm}
\begin{equation}\label{eq:app-HD-estim}
\|H_D^\mu(i\beta)\jmath_0\|^2
\le a_*^{-1}\|R(i\beta,A_{D,\mu})\|.
\end{equation}
Moreover, $B_b+a_*\jmath_0\iota_+C_b=0$ gives exactly $A_{D,\mu}$.
For the second subsystem on $L^2(\Gamma_1)$, with energy
$c_2\|\eta\|^2$, we take $A_2=-c_2I$, $B_2=I$, $C_2=c_2I$, $D_2=0$.
The normalized composite gains are $B_2J=\iota_+, J^*C_2=c_2\jmath_0$.
It is impedance passive since, with $\langle\cdot,\cdot\rangle_2=c_2(\cdot,\cdot)_{L^2}$, \vspace{-1mm}
$$
\operatorname{Re}\langle A_2\eta+B_2u,\eta\rangle_2
=-c_2^2\|\eta\|^2+c_2\operatorname{Re}(u,\eta)_{L^2}
\leq\operatorname{Re}(C_2\eta,u)_{L^2},
$$
and $P_2(i\beta)=C_2(i\beta-A_2)^{-1}B_2=c_2I/(c_2+i\beta)$, so
$\operatorname{Re}P_2(i\beta)=c_2^2I/(c_2^2+\beta^2)$.
The coupling $G_1z_1=J^*C_2\eta=c_2\jmath_0\eta$, $\dot\eta=A_2\eta-B_2JC_b(w,v)$
is exactly \eqref{eq:familytemplate}.
We prove the bound directly, since only the sum of the blocks enters the conclusion. Let $\beta\in\R$,
$X=(x,\eta)\in D(A_\mu)$, $x=(w,v)$, and $F=(f,g,\varphi)=(i\beta-A_\mu)X$,
with $F_w=(f,g)$ the wave part and $\varphi$ the boundary datum. Put $s=1+|\beta|$.
We use the wave energy norm for $x$ and $F_w$ and the $Y_0$ norm for $\eta$ and $\varphi$.
The boundary condition and the $\eta$ equation in \eqref{eq:familytemplate},
together with the dissipation identity \eqref{eq:familydissipation}, give
\begin{equation}\label{eq:coupledenergyidentity}
B_bx=c_2\jmath_0\eta,\quad \iota_+C_bx=\varphi-(i\beta+c_2)\eta,\quad
c_2^2\|\eta\|^2=\operatorname{Re}\langle F_w,x\rangle_{\mu,\mathrm w}
+c_2\operatorname{Re}(\varphi,\eta)_{Y_0}.
\end{equation}
Set $G_D=B_b+a_*\jmath_0\iota_+C_b$ and $R_D=R(i\beta,A_{D,\mu})$.
Since $G_Dx=\jmath_0d$ with $d=a_*\varphi+[c_2-a_*(i\beta+c_2)]\eta\in Y_0$, the lifting
$y=H_D^\mu(i\beta)\jmath_0d$ of \eqref{eq:app-HD-estim} satisfies
$$
y\in D(L_b^\mu),\qquad (i\beta-L_b^\mu)y=0,\qquad G_Dy=\jmath_0d.
$$
Indeed, $x-y\in D(A_{D,\mu})$ and $(i\beta-A_{D,\mu})(x-y)=F_w$, so $x=R_DF_w+y$. Then
\eqref{eq:dampeddecay} and \eqref{eq:app-HD-estim}, with the equivalence of the energy norms, give
$\|x\|\le C(\|F_w\|+s\|\eta\|+\|\varphi\|)$.
Substituting this into \eqref{eq:coupledenergyidentity} and applying Young's inequality yields,
uniformly in $\mu$ and $\beta$,
$$
c_2^2\|\eta\|^2\le C\|F_w\|(\|F_w\|+s\|\eta\|+\|\varphi\|)
+c_2\|\eta\|\|\varphi\|
\le\frac12c_2^2\|\eta\|^2+C(s\|F_w\|+\|\varphi\|)^2,
$$
so $\|\eta\|\le C(s\|F_w\|+\|\varphi\|)$ and
$\|x\|\le C(s^2\|F_w\|+s\|\varphi\|)$, that is,
$\|X\|_\mu\le K_\beta\|(i\beta-A_\mu)X\|_\mu$ with $K_\beta=C(1+\beta^2)$.
Since $A_\mu$ generates a contraction semigroup in the energy norm, $r+i\beta\in\rho(A_\mu)$ for every $r>0$.
Fix $0<r<(2K_\beta)^{-1}$ and put $R_r=R(r+i\beta,A_\mu)$. The last estimate applied to $R_rZ$,
$Z\in\mathcal H_T$, gives $\|R_rZ\|_\mu\le K_\beta\|Z-rR_rZ\|_\mu$ and hence
$\|rR_r\|_\mu\le rK_\beta/(1-rK_\beta)<1$. Thus
$i\beta-A_\mu=(I-rR_r)(r+i\beta-A_\mu)$ is invertible by the Neumann series, so
$i\R\subset\rho(A_\mu)$. Setting $\varphi=0$ and $F_w=0$ in turn gives
$\|R_{11}\|\le Cs^2$, $\|R_{12}\|+\|R_{21}\|\le Cs$ and $\|R_{22}\|\le C$
for the wave and boundary blocks, and $s^2\le2(1+\beta^2)$ yields
\eqref{eq:templatebounds} in the equivalent fixed norm. The power $s^2$ is the
roll-off of the first-order filter, with $s^{-2}\asymp\operatorname{Re}P_2(i\beta)=c_2^2/(c_2^2+\beta^2)$.
This proves the lemma.
\end{proof}

\subsection{An asymmetric polynomial stability perturbation estimate}
\label{app:uniformpoly}

The following estimate is used in Proposition~\ref{prop:closedloopstability}, and related graph-norm
perturbation results are in \cite{Paunonen2012}. The conclusion of Lemma \ref{lem:CuniformPaunonen} is
proved self-contained, for an arbitrary Hilbert perturbation space, asymmetric graph orders $(1,2)$,
and uniformly in $\mu$. 

\begin{lemma}
\label{lem:CuniformPaunonen}
Let $X,Y$ be Hilbert spaces, with norms and adjoints taken in a fixed
inner product. Suppose that $A_\mu$ generate semigroups on $X$ and, uniformly in $\mu$,
\begin{equation}
\label{eq:Cfamilybaseass}
\sup_{t\ge0}\|e^{tA_\mu}\|\leq M,
\quad
i\R\subset\rho(A_\mu),
\quad
\|R(i\beta,A_\mu)\|\leq M_R(1+|\beta|^2).
\end{equation}
Assume
$B_{\mu,\eps}\in\mathcal L(Y,D(A_\mu))$,
$C_\mu^*\in\mathcal L(Y,D((A_\mu^*)^2))$, and
\begin{equation}
\label{eq:Cfamilygraphass}
\sup_\mu\|A_\mu B_{\mu,\eps}\|\le K_B\eps,
\quad
\sup_\mu\|(A_\mu^*)^2C_\mu^*\|\le K_C.
\end{equation}
Then there exist $\eps_P,M_P>0$, independent of $\mu$, such that for every
$0<\eps<\eps_P$,
$A_{\mu,\eps}=A_\mu+B_{\mu,\eps}C_\mu$ on $D(A_\mu)$ generates a uniformly
bounded, strongly stable semigroup and
\begin{equation}
\label{eq:Cfamilyquadres}
i\R\subset\rho(A_{\mu,\eps}),
\quad
\|R(i\beta,A_{\mu,\eps})\|\le M_P(1+|\beta|^2).
\end{equation}
Moreover,
$\|e^{tA_{\mu,\eps}}A_{\mu,\eps}^{-1}\|\le C(1+t)^{-1/2}$ with a constant
uniform in $\mu$ and $0<\eps<\eps_P$.
\end{lemma}

\begin{proof}[Proof of Lemma~\ref{lem:CuniformPaunonen}]
Write $T_\mu(t)=e^{tA_\mu}$. From \eqref{eq:Cfamilybaseass} at $\beta=0$ we get $\sup_\mu\|A_\mu^{-1}\|<\infty$.
By \eqref{eq:Cfamilybaseass} and Borichev--Tomilov~\cite[Theorem~2.4]{BorichevTomilov2010}, applied to
the Hilbert direct sum over any parameter sequence, $\|T_\mu(t)A_\mu^{-1}\|\le C(1+t)^{-1/2}$ with $C$
independent of $\mu$. Since $A_\mu^{-1}$ commutes with $T_\mu(t)$ and $T_\mu(t)=T_\mu(t/2)^2=T_\mu(t/3)^3$,
\begin{equation}
\label{eq:asympowers}
\|T_\mu(t)A_\mu^{-j}\|\leq C_j(1+t)^{-j/2},\qquad j=1,2,3,
\end{equation}
where $C_j$ are independent of $\mu$. In particular, the $C_0$-semigroups $T_\mu(t)$ are strongly stable.
Put
$U_{\mu,\eps}=A_\mu B_{\mu,\eps}$ and
$V_\mu=((A_\mu^*)^2C_\mu^*)^*$. Then
$B_{\mu,\eps}=A_\mu^{-1}U_{\mu,\eps}$,
$C_\mu=V_\mu A_\mu^{-2}$. Combining \eqref{eq:Cfamilygraphass} and \eqref{eq:asympowers}, we obtain \vspace{-1mm}
\begin{equation}
\label{eq:Ctimekernelbounds}
\begin{aligned}
\|C_\mu T_\mu(t)\|&\le K(1+t)^{-1},\ \ \
\|T_\mu(t)B_{\mu,\eps}\|&\le K\eps(1+t)^{-1/2},\\
\|C_\mu T_\mu(t)B_{\mu,\eps}\|&\le K\eps(1+t)^{-3/2},
\end{aligned}
\end{equation}
where constant $K$ is independent of $\mu$ and $\eps$.
Let $S_{\mu,\eps}(t)=e^{t(A_\mu+B_{\mu,\eps}C_\mu)}$.
Variation-of-constants formula of $C_0$-semigroup gives \vspace{-1mm}
$$
C_\mu S_{\mu,\eps}(t)
=C_\mu T_\mu(t)+\int_0^t C_\mu T_\mu(t-\tau) B_{\mu,\eps}(C_\mu S_{\mu,\eps}(\tau))d\tau.
$$
Since $\sup_{t\ge0}(1+t)\int_0^t\frac{d\tau}{(1+t-\tau)^{3/2}(1+\tau)}<+\infty$, the quantity
$N_T:=\sup_{0\le t\le T}(1+t)\|C_\mu S_{\mu,\eps}(t)\|$ satisfies $N_T\le K+K_0\eps N_T$, so for
sufficiently small $\eps_P$ we have $\|C_\mu S_{\mu,\eps}(t)\|\le C(1+t)^{-1}$.
By using the variation-of-constants formula of $C_0$-semigroup again, we obtain
\begin{equation}
\label{eq:asymsemigroupdifference}
\|S_{\mu,\eps}(t)-T_\mu(t)\|\leq K\eps\int_0^t\frac{d\tau}{(1+t-\tau)^{1/2}(1+\tau)}
\le C\eps\frac{\log(2+t)}{\sqrt{1+t}},
\end{equation}
so $S_{\mu,\eps}(t)$ is uniformly bounded and strongly stable.

The resolvent identity
$R(i\beta,A)A^{-2}=(i\beta)^{-2}\bigl(R(i\beta,A)+A^{-1}+i\beta A^{-2}\bigr)$ for $|\beta|>1$,
together with the common bounds on compact $\beta$-sets and \eqref{eq:Cfamilybaseass}, gives
\begin{equation}
\label{eq:Cregres}
\sup_{\mu,\beta}\|R(i\beta,A_\mu)A_\mu^{-2}\|<\infty,
\end{equation}
which, jointly with $\sup_\mu\|A_\mu^{-1}\|<\infty$, yields
$\sup_{\mu,\beta}\|R(i\beta,A_\mu)A_\mu^{-3}\|<\infty$. Combining this with \eqref{eq:Cfamilygraphass}
and $B_{\mu,\eps}=A_\mu^{-1}U_{\mu,\eps}$, $C_\mu=V_\mu A_\mu^{-2}$ gives
$\|C_\mu R(i\beta,A_\mu)B_{\mu,\eps}\|\leq C\eps$ with $C$ independent of $\mu,\eps$.
For smaller $\eps_P$,
$I-C_\mu R(i\beta,A_\mu)B_{\mu,\eps}$ is uniformly invertible and
Woodbury's formula gives
\begin{equation}
\label{eq:asymwoodbury}
\begin{aligned}
R(i\beta,A_{\mu,\eps})={}&R(i\beta,A_\mu)\\&
+R(i\beta,A_\mu)B_{\mu,\eps}\bigl(I-C_\mu R(i\beta,A_\mu)B_{\mu,\eps}\bigr)^{-1}C_\mu R(i\beta,A_\mu).
\end{aligned}
\end{equation}
Thus $i\R\subset\rho(A_{\mu,\eps})$. Now, the resolvent identity
$R(i\beta,A)A^{-1}=(i\beta)^{-1}\bigl(R(i\beta,A)+A^{-1}\bigr)$ for $|\beta|>1$, together with the common bounds on compact $\beta$-sets and \eqref{eq:Cfamilybaseass},  gives
$\sup_{\mu}\|R(i\beta,A_\mu)A_\mu^{-1}\|\le C(1+|\beta|)$ for some $C$ independent of $\mu$.
This, jointly with \eqref{eq:Cregres}, \eqref{eq:Cfamilybaseass} and \eqref{eq:asymwoodbury},
proves \eqref{eq:Cfamilyquadres}. Finally, the uniform $t^{-1/2}$ estimate
follows by applying Borichev--Tomilov~\cite[Theorem~2.4]{BorichevTomilov2010} to the direct sum over arbitrary
pairs $(\mu,\eps)$ with $0<\eps<\eps_P$.
\end{proof}

\begin{lemma}\label{lem:noexp}
Keep the hypotheses of Theorem~\ref{thm:robustregulation} and let
$A_e^{\mu,\eps}$ be the corresponding closed-loop generator. There exist
$\beta_n\to\infty$ and a constant $c>0$, independent of $n$, such that
\begin{equation}\label{eq:resolventlower}
\|R(i\beta_n,A_e^{\mu,\eps})\|\ge c\beta_n.
\end{equation}
Consequently $\sup_{\beta\in\R}\|R(i\beta,A_e^{\mu,\eps})\|=\infty$ and
$T_e^{\mu,\eps}$ is not exponentially stable.
\end{lemma}

\begin{proof}
Exponential stability is excluded first. If $\|T_e^{\mu,\eps}(t)\|\le Me^{-\alpha t}$, then, by
$i\R\subset\rho(A_e^{\mu,\eps})$ (Theorem~\ref{thm:robustregulation}(i)),
$R(i\beta,A_e^{\mu,\eps})=\int_0^\infty e^{-i\beta t}T_e^{\mu,\eps}(t)dt$ gives
$\|R(i\beta,A_e^{\mu,\eps})\|\le M/\alpha$ for every $\beta$, so the sequence in \eqref{eq:resolventlower}
suffices.

Let $(\nu_n,\psi_n)$ be the eigenvalues and eigenfunctions of
\begin{equation}\label{eq:limitrobin}
-\Delta\psi+h\psi=\nu\psi\ \text{in }\Omega,\quad
\partial_\nu\psi+q_1\tau_0\psi=0\ \text{on }\Gamma_0,\quad
\partial_\nu\psi+(c_1+c_2)\tau_1\psi=0\ \text{on }\Gamma_1,
\end{equation}
normalized by $\|\psi_n\|_{L^2(\Omega)}=1$, with Hermitian and coercive form after reducing $\delta_0$.
Compactness gives $\nu_n\to\infty$. Write $\beta_n=\nu_n^{1/2}$ and suppress $n$. Then
$\|\psi\|_{H^1(\Omega)}\le C\beta$, and the multiplicative trace estimate
$\|\iota_+\tau_1u\|_{Y_0}\le C\|u\|_{L^2}^{1/2}\|u\|_{H^1}^{1/2}$, obtained from the divergence theorem
applied to $|u|^2V$ and by density,
where $V\in C_c^\infty(\R^n;\R^n)$ is a smooth field with
$V\cdot\nu=1$ on $\Gamma_1$ 
and then extending by density,
 gives
\begin{equation}\label{eq:eigenbounds}
\|\iota_+\tau_1\psi\|_{Y_0}\le C\beta^{1/2},
\qquad
\|\tau_1\psi\|_{Y_+}\le C\beta .
\end{equation}
By Theorem~\ref{thm:robustregulation}(i) the vector
$X=(w,v,\theta,s_1,s_2,z,\chi)=R(i\beta,A_e^{\mu,\eps})(0,\psi,0,0,0,0,0)$
lies in $D(A_e^{\mu,\eps})$ and $(-\Delta+h-\beta^2)w=\psi$. Put
$M_X=\|X\|_{\mathcal H_e}$ and $y=\tau_1w$. As $v=i\beta w$,
$\|w\|_{L^2}\le M_X/\beta$ and $\|w\|_{H^1}\le M_X$, so
$\|\iota_+y\|_{Y_0}\le C\beta^{-1/2}M_X$ and $\|y\|_{Y_+}\le CM_X$.
Discarding the finitely many $n$ with $\beta_n<2c_2$ or $\min_k|\beta_n-\omega_k|<1$, the
compensator is quasi-static in $y$, $\theta=c_2\iota_+y/(i\beta+c_2)$ and
$\chi=h_a(i\beta)K^\eps R(i\beta,G_1)G_2h_s(i\beta)y$. Since $\|R(i\beta,G_1)\|\le C/\beta$,
$|h_a(i\beta)|\le C/\beta$ and $|h_s(i\beta)|\le C/\beta^2$, the trace theorem gives
$\|\theta\|_{Y_0}\le C\beta^{-3/2}M_X$ and $\|\chi\|_{U_-}\le C\beta^{-4}\|y\|_{Y_+}\le C\beta^{-4}M_X$.
Testing $(-\Delta+h-\beta^2)w=\psi$ against $\psi$ and using
\eqref{eq:limitrobin} in Green's identity cancels the Robin terms on both
boundary components, and the boundary condition in \eqref{eq:physicaloperator}
leaves
$$
1=-\langle c_2\jmath_0\theta+\chi,\tau_1\psi\rangle_{U_-,Y_+}
\le c_2\|\theta\|_{Y_0}\|\iota_+\tau_1\psi\|_{Y_0}
+\|\chi\|_{U_-}\|\tau_1\psi\|_{Y_+}
\le C(\beta^{-1}+\beta^{-3})M_X .
$$
For large $n$ the forcing has norm one,
$\|(0,\psi,0,0,0,0,0)\|_{\mathcal H_e}\asymp1$, so
$\|R(i\beta_n,A_e^{\mu,\eps})\|\ge cM_X\ge c\beta_n$, which is
\eqref{eq:resolventlower} after discarding finitely many $n$ and renaming $c$.
This rules out exponential stability.
\end{proof}

\subsection{Stability of the closed-loop system}
\label{sec:closedloopstability}

Put $s_{k,j}=m_k-j+1$ and $R_{\mu,k}=R(i\omega_k,A_f^\mu)$.
With the graph norm
$\|x\|_{D(A_f^\mu)}=\|x\|_{\mathcal H_f}+\|A_f^\mu x\|_{\mathcal H_f}$,
the finite-frequency resolvent bounds \eqref{eq:filteredbounds} and
$A_f^\mu R_{\mu,k}=i\omega_kR_{\mu,k}-I$ give $R_{\mu,k}:\mathcal H_f\to D(A_f^\mu)$ with
a common bound $\sup_{\mu,k}\norm{R_{\mu,k}}_{\mathcal{L}(\mathcal H_f,D(A_f^\mu))}\le C_R$ for some $C_R>0$.
$\Pi:[H^{1/2}(\Gamma_1)]^m\to D(A_f^\mu)$ is given by
$\Pi z=\sum_{k=1}^N\sum_{j=1}^{m_k}\Pi_{k,j}z_{k,j}\in D(A_f^\mu)$ for 
$z=(z_{k,j})\in [H^{1/2}(\Gamma_1)]^m$.

\vspace{1mm}
\begin{lemma}
\label{lem:invariantgraph}
There exists $\eps_g>0$ such that, for $0<\eps<\eps_g$ and
$\delta_\mu<\delta_0$, equation
\begin{equation}
\label{eq:riccati}
A_f^\mu\Pi-\Pi G_1+B_f^\mu K^\eps-\Pi G_2C_f^\mu\Pi=0
\end{equation}
has a unique solution $\Pi_{\mu,\eps}$ in a fixed bounded weighted ball
of operators from $[H^{1/2}(\Gamma_1)]^m$ into $D(A_f^\mu)$.
Its columns satisfy, uniformly in $\mu,k,j$,
\begin{equation}\label{eq:graphbounds}
\begin{array}{l}
\|\Pi_{\mu,\eps,k,j}\|_{\mathcal L(H^{1/2}(\Gamma_1),D(A_f^\mu))}
\le C\eps^{s_{k,j}},\\
\Pi_{\mu,\eps,k,j}
=R_{\mu,k}B_f^\mu K_{k,j}^\eps+\mathcal O(\eps^{s_{k,j}+1})
\quad\hbox{in the same graph norm},\\
C_f^\mu\Pi_{\mu,\eps,k,j}
=-\eps^{s_{k,j}}\bigl(a_{j-1,k}I+E_{\mu,k,j}\bigr)
+\mathcal{O}(\eps^{s_{k,j}+1}),
\end{array}
\end{equation}
where
\begin{equation}
\label{eq:coefficienterror}
E_{\mu,k,j}=a_{j-1,k}(P_k^\mu P_k^{-1}-I),\qquad
\|E_{\mu,k,j}\|\le C\delta_\mu.
\end{equation}
In particular,
\begin{equation}\label{eq:effectiveinput}
B_{\mu,\eps}:=-\Pi_{\mu,\eps}G_2
\in\mathcal L(H^{1/2}(\Gamma_1),D(A_f^\mu)),\qquad
\|A_f^\mu B_{\mu,\eps}\|\le C\eps.
\end{equation}
\end{lemma}

\begin{proof}
For columns $F_{k,j}:H^{1/2}(\Gamma_1)\to\mathcal H_f$, the equation
$A_f^\mu\Pi-\Pi G_1=F$ gives $(A_f^\mu-i\omega_kI)\Pi_{k,j}=F_{k,j}+\Pi_{k,j-1}$, hence
\begin{equation}\label{eq:sylvesterrecursion}
\Pi_{k,0}=0,\quad
\Pi_{k,j}=-R_{\mu,k}\bigl(F_{k,j}+\Pi_{k,j-1}\bigr),
\qquad 1\le j\le m_k.
\end{equation}
Denote this solution map by $\mathcal R_\mu$ and set
$$
\begin{aligned}
\|F\|_{\eps,0}&=\max_{k,j}\eps^{-s_{k,j}}
\|F_{k,j}\|_{\mathcal L(H^{1/2}(\Gamma_1),\mathcal H_f)},\\
\|\Pi\|_{\eps,1}&=\max_{k,j}\eps^{-s_{k,j}}
\|\Pi_{k,j}\|_{\mathcal L(H^{1/2}(\Gamma_1),D(A_f^\mu))}.
\end{aligned}
$$
From \eqref{eq:sylvesterrecursion} and $\sup_{\mu,k}\norm{R_{\mu,k}}_{\mathcal{L}(\mathcal H_f,D(A_f^\mu))}\le C_R$, for each column,
\begin{equation}
\norm{\Pi_{k,j}}_{\mathcal{L}(\mathcal H_f,D(A_f^\mu))}
\le C_R\norm{F_{k,j}}_{\mathcal H_f}+C_R\norm{\Pi_{k,j-1}}_{\mathcal{L}(\mathcal H_f,D(A_f^\mu))}.
\end{equation}
Divide by $\varepsilon^{s_{k,j}}$:
\begin{equation}
\varepsilon^{-s_{k,j}}\norm{\Pi_{k,j}}_{\mathcal{L}(\mathcal H_f,D(A_f^\mu))}
\le C_R\norm{F}_{\varepsilon,0}
+C_R\,\varepsilon\cdot\varepsilon^{-s_{k,j-1}}\norm{\Pi_{k,j-1}}_{\mathcal{L}(\mathcal H_f,D(A_f^\mu))}.
\end{equation}
Writing $\Lambda_j:=\varepsilon^{-s_{k,j}}\norm{\Pi_{k,j}}_{\mathcal{L}(\mathcal H_f,D(A_f^\mu))}$
(for a fixed $k$), $\Lambda_0=0$, and
\begin{equation}
\Lambda_j\le C_R\norm{F}_{\varepsilon,0}+C_R\varepsilon\,\Lambda_{j-1},
\end{equation}
induction gives, for $0<\varepsilon\leq\min\{1, (2C_R)^{-1}\}$, 
\begin{equation}
\Lambda_j\le C_R\Bigl(1+C_R\varepsilon+\cdots+(C_R\varepsilon)^{j-1}\Bigr)
\norm{F}_{\varepsilon,0}
\le 2C_R\norm{F}_{\varepsilon,0},
\end{equation}
uniformly in $j\le m_k$.  Hence
\begin{equation}\label{eq:Rbound}
\norm{\mathcal R_\mu F}_{\varepsilon,1}
\le 2C_R\norm{F}_{\varepsilon,0}
=:C_{\mathcal R}\norm{F}_{\varepsilon,0},
\end{equation}
with $C_{\mathcal R}$ independent of $\mu$, $\varepsilon$, $k$, $j$.
By~\eqref{eq:simplegains}, $K_{k,j}^{\eps}=-\eps^{m_k-j+1}a_{j-1,k}P_k^{-1}$, and $\|B_f^\mu\|$ is bounded \eqref{eq:filterregularity},
$\varepsilon^{-s_{k,j}}\|{B_f^\mu K^\varepsilon_{k,j}}\|_{\mathcal L(H^{1/2}(\Gamma_1),\mathcal H_f)}
\le |{a_{j-1,k}}|\|{B_f^\mu}\|\|{P_k^{-1}}\|
\le C_K$ for some $C_K>0$, which gives
$\|B_f^\mu K^\eps\|_{\eps,0}\le C_K$. If
$\|\Pi\|_{\eps,1}\le R$, then
$$
\Pi G_2=\sum_{k=1}^N\Pi_{k,m_k},\qquad
\|\Pi G_2\|_{\mathcal L(H^{1/2}(\Gamma_1),D(A_f^\mu))}
\le NR\eps,
$$
and hence
$\|\Pi G_2C_f^\mu\Pi\|_{\eps,0}\le C\eps R^2$.
For $\|\Pi\|_{\eps,1},\|\widehat\Pi\|_{\eps,1}\le R$, the same estimate gives
$$
\|\Pi G_2C_f^\mu\Pi-\widehat\Pi G_2C_f^\mu\widehat\Pi\|_{\eps,0}
=\|(\Pi-\hat\Pi)G_2C_f^\mu\Pi+\hat\Pi G_2C_f^\mu(\Pi-\hat\Pi)\|_{\eps,0}
\leq C\eps R\|\Pi-\widehat\Pi\|_{\eps,1}.
$$
Choose $R>2C_RC_K$ and then $\eps_g\le1$ sufficiently small. Thus
$$
\Phi_{\mu,\eps}(\Pi)
=\mathcal R_\mu(-B_f^\mu K^\eps+\Pi G_2C_f^\mu\Pi)
$$
is a contraction of this ball into itself, uniformly in $\mu$, and the
Banach fixed-point theorem gives $\Pi_{\mu,\eps}$.

Columnwise,~\eqref{eq:riccati} gives
\begin{equation}
\label{eq:graphcolumn}
\begin{aligned}
\Pi_{\mu,\eps,k,j}={}&R_{\mu,k}B_f^\mu K_{k,j}^\eps
-R_{\mu,k}\Pi_{\mu,\eps,k,j-1}
-R_{\mu,k}\Pi_{\mu,\eps}G_2C_f^\mu\Pi_{\mu,\eps,k,j}.
\end{aligned}
\end{equation}
The last two terms are $\mathcal O(\eps^{s_{k,j}+1})$ in the graph norm,
with the $j-1$ term absent for $j=1$. Applying $C_f^\mu$ and using
\eqref{eq:filteredtransfer} and~\eqref{eq:simplegains} gives
$$
C_f^\mu\Pi_{\mu,\eps,k,j}
=-\eps^{s_{k,j}}a_{j-1,k}P_k^\mu P_k^{-1}
+\mathcal{O}(\eps^{s_{k,j}+1}).
$$
Together with~\eqref{eq:targettransfers}, this proves
\eqref{eq:coefficienterror} and~\eqref{eq:effectiveinput}.
\end{proof}

\begin{proposition}
\label{prop:closedloopstability}
There exist $\delta_*,\eps_*>0$, with $\delta_*$ independent of $\eps$,
such that~\eqref{eq:mainstability} holds and
$T_e^{\mu,\eps}(t)$ is strongly stable whenever $\delta_\mu<\delta_*$ and $0<\eps<\eps_*$.
\end{proposition}

\begin{proof}
Write $\Pi=\Pi_{\mu,\eps}$ and set $D_{\mu,\eps}=G_1+G_2C_f^\mu\Pi$.
Let $M=\max\{m_k:k=1,2,...,N\}$ and define
\begin{equation}
\label{eq:jordanscaling}
T_{\eps,k}=\operatorname{diag}
(\eps^{M-m_k}I,\eps^{M-m_k+1}I,\ldots,\eps^{M-1}I),\qquad
T_\eps=\operatorname{diag}_kT_{\eps,k},
\end{equation}
where $I$ is the identity operator  on $H^{1/2}(\Gamma_1)$.
If a last-row feedback entry comes from column $j$ of source frequency block $r$, its total exponent is
$-(M-1)+(m_r-j+1)+(M-m_r+j-1)=1$.
From this fact and  $C_f^\mu\Pi_{\mu,\eps,k,j}=-\eps^{s_{k,j}}\bigl(a_{j-1,k}I+E_{\mu,k,j}\bigr)
 +\mathcal{O}(\eps^{s_{k,j}+1})$ with $\|E_{\mu,k,j}\|\le C\delta_\mu$ in \eqref{eq:graphbounds}, we obtain
\begin{equation}
\label{eq:scaledblock}
T_\eps^{-1}D_{\mu,\eps}T_\eps
=\Omega_0+\eps F_\mu+\eps^2\mathcal R_{\mu,\varepsilon},\qquad
\Omega_0=\operatorname{diag}_k i\omega_kI,
\end{equation}
where $\mathcal R_{\mu,\varepsilon}$ is uniformly bounded  with respect to $\mu$ for $\delta_\mu<\delta_0$ and sufficiently small $\eps$.
The diagonal block $(F_\mu)_{kk}$ of $F_\mu$  differs by $\mathcal O(\delta_\mu)$ from $F_k^0\otimes I_{H^{1/2}(\Gamma_1)}$, i.e.,
$(F_\mu)_{kk}=F_k^0\otimes I_{H^{1/2}(\Gamma_1)}+\mathcal O(\delta_\mu)$, where
\begin{equation}\label{eq:companion}
F_k^0=
\begin{pmatrix}
0&1&&0\\
&0&1&\\
&&\ddots&1\\
-a_{0,k}&-a_{1,k}&\cdots&-a_{m_k-1,k}
\end{pmatrix},
\end{equation}
and the off-diagonal blocks of $F_\mu$ are uniformly bounded.
Since the polynomial in~\eqref{eq:hurwitz} is Hurwitz, one can choose
$H_k^0>0$ satisfying
$(F_k^0)^*H_k^0+H_k^0F_k^0=-I_{m_k}$.
Put $H_k=H_k^0\otimes I$ and $H_0=\operatorname{diag}_kH_k$.
Choose $\delta_*>0$ within the preceding neighborhoods so that
\begin{equation}
\label{eq:diagonalmargin}
(F_\mu)_{kk}^*H_k+H_k(F_\mu)_{kk}\le-c_0I,
\qquad \delta_\mu<\delta_*,
\end{equation}
for some $c_0>0$ and all $k$.
Note that this choice is made before reducing $\eps$, hence $\delta_*>0$ is independent of $\eps$.
For distinct frequencies $k\ne r$, define
$(Q_\mu)_{kr}=-\frac{(F_\mu)_{kr}}{i(\omega_k-\omega_r)}$, $(Q_\mu)_{kk}=0,$
and take $Q_\mu=0$ if there is only one frequency. The finite frequency
separation $\inf_{k\neq r}|{\omega_k-\omega_r}|>0$ gives $\sup_\mu\|Q_\mu\|<\infty$, so $I+\eps Q_\mu$ is
uniformly invertible for small $\eps$. Moreover,
\begin{equation}\label{eq:decoupledblock}
\begin{aligned}
&(I+\eps Q_\mu)^{-1}
(\Omega_0+\eps F_\mu+\eps^2R_{\mu,\eps})(I+\eps Q_\mu)\\
&\hspace{15mm}=\Omega_0+\eps F_{\mu,d}
+\eps^2\widehat R_{\mu,\eps}:=\widehat{D}_{\mu,\eps},
\end{aligned}
\end{equation}
where $F_{\mu,d}=F_{\mu}+\Omega_0Q_\mu-Q_\mu\Omega_0$ and
$\widehat{\mathcal{R}}_{\mu,\eps}$ is uniformly bounded, using the
uniform bounds on $Q_\mu$, $F_\mu$, $R_{\mu,\varepsilon}$ and
$(I+\varepsilon Q_\mu)^{-1}$.
From the definition of $Q_{\mu}$, it is direct to verify that $F_{\mu,d}=\operatorname{diag}_k(F_\mu)_{kk}$.
Combining this and \eqref{eq:diagonalmargin}, by $\Omega_0^*=-\Omega_0$ and the fact that
 $H_0$ commutes with $\Omega_0$, it is easy to verify
 that 
for some $\eps_d>0$ chosen after $\delta_*$,
$$
(\Omega_0+\eps F_{\mu,d}+\eps^2\widehat R_{\mu,\eps})^*H_0
+H_0(\Omega_0+\eps F_{\mu,d}+\eps^2\widehat R_{\mu,\eps})
\le-\tfrac12c_0\eps I.
$$
Since by \eqref{eq:scaledblock} and \eqref{eq:decoupledblock},
$D_{\mu,\varepsilon}$ is similar to $\widehat{D}_{\mu,\eps}$
with a similarity bounded uniformly in $\mu$ for fixed
$\varepsilon$, we have that for each fixed $0<\eps<\eps_d$, there are
$M_\eps,\gamma_\eps>0$, independent of $\mu$, such that
$$
\|e^{tD_{\mu,\eps}}\|\le M_\eps e^{-\gamma_\eps t},\qquad t\ge0.
$$

Next set $A_{+,\mu,\eps}=A_f^\mu-\Pi_{\mu,\eps}G_2C_f^\mu$, $D(A_{+,\mu,\eps})=D(A_f^\mu)$.
By~\eqref{eq:filterregularity},~\eqref{eq:filteredbounds},
\eqref{eq:effectiveinput}, and Lemma~\ref{lem:CuniformPaunonen}, there exist two constants $\eps_P>0$ and $C>0$ independent of $\mu$ such that for
$0<\eps<\eps_P$ these upper-block semigroups are uniformly bounded and
strongly stable, and
$$
i\R\subset\rho(A_{+,\mu,\eps}),\quad
\|R(i\beta,A_{+,\mu,\eps})\|\le C(1+|\beta|^2),\quad
\|e^{tA_{+,\mu,\eps}}A_{+,\mu,\eps}^{-1}\|
\le C(1+t)^{-1/2},
$$
uniformly in $\mu$.

The change of variables $x_f(t)=\xi(t)+\Pi_{\mu,\eps}z(\cdot,t)$ gives
\begin{equation}\label{eq:triangularsystem}
\begin{cases}
\dot\xi(t)&=A_{+,\mu,\eps}\xi(t),\\
\partial_tz(\cdot,t)&=G_2C_f^\mu\xi(t)+D_{\mu,\eps}z(\cdot,t).
\end{cases}
\end{equation}
It is a bounded, domain-preserving similarity because
$\Pi_{\mu,\eps}[H^{1/2}(\Gamma_1)]^m\subset D(A_f^\mu)$. Choose
$$\eps_*=\min\{1,\eps_g,\eps_d,\eps_P\}.$$
The exponential stability of $D_{\mu,\eps}$, boundedness and strong
stability of the upper block, and the variation-of-constants formula
show that~\eqref{eq:triangularsystem} generates a bounded, strongly
stable semigroup, uniformly in $\mu$ for each fixed $\eps$.
Let $\mathcal A_{\mu,\eps}$ denote the operator of
\eqref{eq:triangularsystem} on $\mathcal H_f\times H^{1/2}(\Go;\C^m)$: $\mathcal A_{\mu,\eps}=\Big(\begin{smallmatrix}
A_{+,\mu,\varepsilon} & 0\\
G_2C_f^\mu & D_{\mu,\varepsilon}
\end{smallmatrix}\Big)$, a direct multiplication verifies the resolvent given by
$$
R(i\beta,\mathcal A_{\mu,\eps})
=\begin{pmatrix}
R(i\beta,A_{+,\mu,\eps})&0\\
R(i\beta,D_{\mu,\eps})G_2C_f^\mu R(i\beta,A_{+,\mu,\eps})
&R(i\beta,D_{\mu,\eps})
\end{pmatrix},
$$
Since, for fixed $\eps$,
$\sup_{\delta_\mu<\delta_*,\,\beta\in\R}
\|R(i\beta,D_{\mu,\eps})\|<\infty,$
we obtain
$$
i\R\subset\rho(\mathcal A_{\mu,\eps}),\qquad
\|R(i\beta,\mathcal A_{\mu,\eps})\|
\le C_\eps(1+|\beta|^2).
$$
The same Hilbert direct-sum argument as in
Lemma~\ref{lem:CuniformPaunonen}, followed by the Borichev--Tomilov
theorem, gives
$$
\|e^{t\mathcal A_{\mu,\eps}}\mathcal A_{\mu,\eps}^{-1}\|\leq C_\eps(1+t)^{-1/2},
$$
uniformly in $\mu$ for each fixed $\eps$. Finally, the graph and physical
similarities have uniform-in-$\mu$ bounds for fixed $\eps$.
Proposition~\ref{prop:realization} therefore yields
\eqref{eq:mainstability} and strong stability on $\mathcal H_e$.
\end{proof}

\begin{remark}\label{rem:twographs}
The actuator and sensor filters have different roles.
The first-order actuator converts
the rough Neumann boundary input, which is naturally realized through
an extrapolation-space control operator, into the bounded input operator
$B_f^\mu$. The invariant graph then supplies one additional
input-side graph order through
$B_{\mu,\eps}=-\Pi_{\mu,\eps}G_2
\in\mathcal L(H^{1/2}(\Gamma_1),D(A_f^\mu)).$
The second-order sensor gives 
$(C_f^\mu)^*
H^{1/2}(\Gamma_1)$ $
\subset D(((A_f^\mu)^*)^2),$
and hence provides two adjoint graph orders on the output side.
Consequently, the effective perturbation pair has graph orders $(1,2)$,
which gives
$$
\|C_f^\mu e^{tA_f^\mu}B_{\mu,\eps}\|
\le C\eps(1+t)^{-3/2}.
$$
The latter kernel is integrable and is exactly what is needed in the
Volterra argument. If both filters were first order, the present estimates
would give only $\mathcal O(\eps(1+t)^{-1})$, which is not integrable. Thus the
present proof does not justify two simultaneous first-order filters.
The state $\theta$ is a separate dynamic boundary compensator and is not
a graph-regularizing filter stage.
\end{remark}

\section*{Disclosure on AI Use}
AI tools were used for language editing and, at the authors' direction, as an
auxiliary aid in checking algebraic manipulations and in drafting revisions of
some passages of the proofs in the appendix.  All theorems, all mathematical arguments,
and their final verification are the authors' own, and the authors assume
responsibility for all content.

{}

\end{document}